\documentclass[11pt]{amsart}

\usepackage[utf8]{inputenc}
\usepackage[T1]{fontenc}
\usepackage[english]{babel}

\usepackage{amsfonts, amssymb, amsmath, amsthm}
\usepackage{dsfont}

\usepackage{graphicx}
\usepackage{xcolor}
\usepackage{url}
\usepackage{hyperref}

\usepackage{a4wide}
\usepackage{multicol}
\usepackage[title]{appendix}
\numberwithin{equation}{section}

\newtheorem{lemma}{Lemma}[section]
\newtheorem{proposition}{Proposition}[section]
\newtheorem{theorem}{Theorem}[section]
\newtheorem{corollary}{Corollary}[section]
\newtheorem{definition}{Definition}[section]
\newtheorem{remark}{Remark}[section]

\newtheorem{Assumption}[theorem]{Assumption}
\numberwithin{equation}{section}
\title{On the regularized nonlinear Shr\"odinger equation outside several convex obstacles}
\author[L. Aloui]{Lassaad Aloui}
\address{ Universit\'e de Tunis El Manar, Facult\'e des Sciences de Tunis, D\'epartement de
Math\'ematiques, Laboratoire  \'Equations aux D\'eriv\'ees
Partielles LR03ES04,  2092 Tunis,
Tunisia}
\email{lassaad.aloui@fst.utm.tn}

\author[A. A. Louriemmi ]{Ahmed Amine Louriemmi}
\address{Universit\'e de Tunis El Manar, Facult\'e des Sciences de Tunis, D\'epartement de
Math\'ematiques, Laboratoire  \'Equations aux D\'eriv\'ees
Partielles LR03ES04,  2092 Tunis,
Tunisia}
\email{louriemmia@gmail.com}
\date{\today}
\begin{document}
	\maketitle
	
		\begin{abstract}
        In this paper, we study the well-posedness of the regularized nonlinear Schr\"odinger  equation in the exterior domain of several convex obstacles. A key step is the proof of a Kato-type smoothing effect for derivatives of order $s \geq \tfrac{1}{2}$, under an exterior geometric control condition; this extends previous results restricted to $|s|<\tfrac{1}{2}$. When combined with Ivanovici's Strichartz estimates for strictly convex obstacles, this yields Strichartz inequalities without derivative loss in the presence of multiple obstacles. These linear tools enable us to establish local well-posedness in $H^1_0(\Omega)$ and $L^2(\Omega)$, together with Strichartz regularity, blow-up criteria, and improved smoothing properties. Our results extend the theory of the NLS in exterior domains to the regularized setting and highlight the stabilizing role of fractional damping in the presence of trapped rays.
\end{abstract}
	\section*{Introduction}
	
This paper is devoted to the study of the regularized nonlinear  Schr\"odinger equation in exterior domain
	\[
	(RNLS)\left\{
	\begin{array}{lcr}
		i\partial_{t}u-\Delta_D u+ ia(-\Delta_D)^{\frac{1}{2}}au=\lambda |u|^{\alpha}u & \;\mathbb{R}_{+}\times\Omega, \\ 
		u_{|\mathbb{R}_{+}\times\partial\Omega}=0 & \\ 
		u(0,.)=u_{0} & \; \Omega,
	\end{array}
	\right.
	\]
Here, $\alpha>0$, $\lambda \in \mathbb{C}$,  $\Omega = \mathbb{R}^d \setminus\mathcal{K}$ is the exterior of a compact obstacle $\mathcal{K}$ whose boundary $\partial\Omega$ is of class $C^\infty$ and $a\in C_0^\infty (\overline{\Omega})$. 
The operator $\Delta_D$ denotes the Dirichlet-Laplace operator on $\Omega$ with domain $H_0^1(\Omega) \cap H^2(\Omega)$. Establishing local well-posedness for $(RNLS)$ in $H^1_0(\Omega)$ and $L^2(\Omega)$ hinges on two key regularity properties of the linear propagator $e^{tA_a}$ (where $A_a = -i\Delta_D - a(-\Delta_D)^{1/2}a$): Strichartz estimates and the local smoothing effect. Consequently, a primary focus of this work is to derive these estimates for the associated linear equation. 

It is well established that the regularity of solutions to the Schr\"odinger equation is strongly influenced both by the geometry of the underlying domain and by the support of the regularizing term $a$. For completeness, we recall some of the main results in this direction. 

\

A vast literature exists on local existence for the standard nonlinear Schr\"odinger equation (corresponding to $\Omega = \mathbb{R}^d$ and $a=0$). In particular, the problem is known to be locally well posed in the energy space $H^1(\mathbb{R}^d)$ for $0 < \alpha \leq \tfrac{4}{d-2}$, and in $L^2(\mathbb{R}^d)$ for $0 < \alpha \leq \tfrac{4}{d}$. We refer to the books by Bourgain \cite{B1999}, Cazenave \cite{C2003}, and Sulem-Sulem \cite{SS1999} and the references therein. The proof of local well-posedness relies on the classical Picard iteration scheme, where the nonlinear term can be controlled thanks to certain smoothing properties of the free Schr\"odinger evolution. The key ingredient in this context is the family of Strichartz estimates,
\[\|e^{it\Delta}u_0\|_{L^{p}_{T} L^{q}(\mathbb{R}^d)} \leq C_T \|u_{0}\|_{L^{2}(\mathbb{R}^d)},\]
valid for admissible pairs $(p,q)$ (See the definition below). In addition, the free Schr\"odinger equation is known to exhibit the Kato smoothing property. More precisely, if $u_{0} \in L^{2}(\mathbb{R}^{d})$, then the corresponding solution satisfies the global-in-time estimate
\[
\int_{\mathbb{R}} \big\| \langle x \rangle^{-s} (-\Delta)^{\tfrac{1}{4}} e^{it\Delta}u_0 \big\|^{2}_{L^{2}(\mathbb{R}^{d})}\, dt 
   \leq C \|u_{0}\|^{2}_{L^{2}(\mathbb{R}^{d})}, 
   \qquad s > \tfrac{1}{2},
\]
where $\langle x \rangle = (1+|x|^{2})^{1/2}$. This $H^{1/2}$-smoothing effect was first obtained in the Euclidean setting by Constantin-Saut \cite{CS1989}, Sj\"olin \cite{S1987}, Ruiz and Vega \cite{RV1993}, and later extended by Doi \cite{D1996,D2000} to a local-in-time framework for variable-coefficient operators associated with non-trapping metrics.

For exterior domains and $a=0$, Burq, G\'erard, and Tzvetkov \cite{BGT2004} established, under the non-trapping condition, a local smoothing estimate: 
\begin{equation}
\label{SEE}
\|\psi e^{it\Delta_D}u_0\|_{L^{2}([0,T]; H_D^{s+\tfrac{1}{2}}(\Omega))} \leq C \|u_0\|_{H^{s}_{D}(\Omega)}, 
\quad \psi \in C_{0}^{\infty}(\mathbb{R}^d), \; s \in [0,1],
\end{equation}
where $H_D^s(\Omega)$ is given by the definition \ref{def H_D^s} below.    
As a consequence, they derived Strichartz estimates with a derivative loss:
 \[ 
\|e^{it\Delta_D}u_0\|_{L^{p}_{T} W^{s,q}(\Omega)} \leq C_T \|u_{0}\|_{H^{s+\tfrac{1}{p}}_{D}(\Omega)},
\] 
for any admissible pair $(p,q)$ and $s \in [0,1]$. These estimates enabled them to prove the local well-posedness of the nonlinear Schr\"odinger equation in exterior of non-trapping obstacle,  specifically in  $H^1_0(\Omega)$ for $0 < \alpha < \tfrac{2}{d-2}$ and in $L^2(\Omega)$ for $0 < \alpha < \tfrac{2}{d}$. Furthermore, Burq \cite{B2004} showed that the non-trapping condition is in fact necessary for the $H^{1/2}$-smoothing property. In the specific case of several convex obstacles satisfying appropriate geometric conditions, he proved that a smoothing effect still holds, though with a loss of $\varepsilon > 0$:
\[
\|\chi e^{it\Delta_D}u_0\|_{L^{2}\big(H^{\tfrac{1}{2}-\varepsilon}(\Omega)\big)} 
   \leq C \|u_{0}\|_{L^{2}(\Omega)}.
\]
where $\chi$ is compactly supported.
In \cite{An2008}, Anton established refined results showing that Strichartz estimates hold with a loss of $\dfrac{1}{2p}$ derivatives. The approach in \cite{An2008} combines local smoothing estimates \eqref{SEE} with a semiclassical parametrix construction, instead of relying on Sobolev embedding. This was further improved in \cite{BSS2012}, where the authors' parametrix construction reduced the loss to $\dfrac{1}{3p}$ derivatives, which remains the best known bound for admissible pairs, except in the presence of strictly convex obstacles. In the case of an exterior domain to a strictly convex body, Ivanovici \cite{IO2010}, employing the Melrose-Taylor parametrix construction, obtained the full range of Strichartz estimates (excluding the endpoint cases) under Dirichlet boundary conditions.

By analogy with the stabilization problem, the first author \cite{A20080,A2008} introduced the notion of a forced smoothing effect for the Schr\"odinger equation. The idea is to act on the equation by adding the regularizing term $ia(-\Delta_D)^{1/2}a$ , thereby inducing  additional smoothing properties.  In bounded domains,  Aloui \cite{A2008}, using the approach developed in \cite{BGT2004} and under the geometric control condition, established the following smoothing estimate:
\begin{equation}\label{eq:smoothing}
\|e^{tA_a}u_0\|_{L^{2}([\varepsilon,T], H^{s+1}_{D}(\Omega))}
\leq C \|u_{0}\|_{H^{s}_{D}(\Omega)},
\end{equation}
where $0<\varepsilon<T<\infty$. By iterating this estimate, Aloui further derived a $C^\infty-$smoothing effect for the linear regularized Schr\"odinger equation. In \cite{AKV2013}, Aloui, Khenissi, and Vodev  proved that the geometric control condition is not required in order to obtain this forced $C^\infty-$smoothing effect.

For exterior domains, Aloui, Khenissi, and Robbiano \cite{AKR2012}, by combining the approaches of Robbiano and Zuily \cite{RZ2009} with those of Aloui and Khenissi \cite{AK2007} and under the Exterior Geometric Control condition, established the Kato smoothing effect:
\begin{equation}\label{3.2}
\|\chi e^{tA_a} u_0\|_{L^{2}([0,T], H^{s+\tfrac{1}{2}}(\Omega))}
\leq C  \|u_{0}\|_{H^{s}(\Omega)},\quad s \in \left(-\tfrac{1}{2}, \tfrac{1}{2}\right). 
\end{equation} 
In \cite{K2015}, Karmous built on this Kato smoothing effect and the approach of \cite{BSS2012} to prove, still under the Exterior Geometric Control condition, Strichartz estimates for the linear regularized Schr\"odinger equation with a loss of derivatives.

The first objective of this paper is to prove Strichartz estimates for the linear regularized Schr\"odinger equation \textbf{without derivative loss} in the case of the exterior of several strictly convex obstacles. Our strategy is to extend the Kato smoothing effect \eqref{3.2} to the range $s \geq \tfrac{1}{2}$, and to combine it with the Strichartz estimates for exterior domains with strictly convex obstacles established by Ivanovici \cite{IO2010}. We begin by recalling the Exterior Geometric Control condition ($EGC$), introduced by Aloui and Khenissi \cite{AK2002}.
\begin{definition} 
Let $\omega$ be a subset of $\Omega$. We say that $\omega$ satisfies the Exterior Geometric Control condition (EGCC) if, for every $R > 0$ such that $\mathcal{K} \subset B(0,R)$, there exists $T_{R} > 0$ with the property that every generalized bicharacteristic ray $\gamma$ starting from $\Omega \cap B(0,R)$ at time $t=0$ satisfies one of the two following conditions
\begin{enumerate}
\item $\gamma$ leaves $B(0,R)$ before time $T_{R}$,
\item $\gamma$ intersects $\omega$ between times $0$ and $T_{R}$.
\end{enumerate}\end{definition} 
  We consider the operator $A = -\Delta_D + I$ on $L^2(\Omega)$ defined on $D(A) = H^2_D(\Omega) = \{ u \in H^2(\Omega) \mid u\vert{}_\Gamma = 0 \}$. Below, we introduce the definition of the spaces $H^s_D(\Omega)$ for $s \in [-1,\infty)$.
\begin{definition}\label{def H_D^s}
For any $s \ge 0$, the fractional power $A^{s/2} = (-\Delta_D + I)^{s/2}$ is defined via the spectral theorem or functional calculus. The space $H^s_D(\Omega)$ is defined as
\[
H^s_D(\Omega) := D\left(A^{s/2}\right)= \left\{ u \in L^2(\Omega) \;\middle|\; \int_{1}^{\infty} \lambda^s \, d\|E_\lambda u\|_{L^2(\Omega)}^2 < \infty \right\},\] where $\{E_\lambda\}_{\lambda \ge 1}$ is the spectral resolution of $A$.
Equipped with the inner product $\langle u, v \rangle_{H^s_D(\Omega)} := \langle A^{s/2}u, A^{s/2}v \rangle_{L^2(\Omega)}$, it is a Hilbert space with graph norm
\[
\|u\|_{H^s_D(\Omega)} = \|A^{s/2} u\|_{L^2(\Omega)}.
\]
For $s \in [-1, 0)$, $H^s_D(\Omega)$ is defined by duality as $(H^{-s}_D(\Omega))^*$ with respect to the pivot space $L^2(\Omega)$.
\end{definition}
In the remainder of the paper, we denote by $\omega_a: = \{x \in \Omega : a(x) \neq 0\}$ the regularizing set. Furthermore, for a Banach space $X$, we use the notation $L^p_T(X) = L^p([0, T], X)$.

Our first result is as follows.
\begin{theorem}\label{theorem00}
Assume that $\omega_a$ satisfies the EGCC. Let  $T>0$. 
\begin{itemize}
    \item[(i)] If $s\in[-1,1]$, then there exists $C=C(s,T)$ such that 
    \begin{equation}\label{eq00}
		\sup_{t\in[0,T]}\|e^{tA_{a}}u_{0}\|_{H^{s}_{D}(\Omega)}\leq C\|u_{0}\|_{H^{s}_{D}(\Omega)}, \quad \forall u_{0}\in H^{s}_{D}(\Omega).
	\end{equation}
    \item[(ii)] If $s\in[0,1]$ and $\chi\in C^{\infty}_{0}(\mathbb{R}^d)$, then there exists $C=C(\chi,s,T)>0$ such that
	\begin{equation}\label{eq0}
		\|\chi e^{tA_{a}}u_{0}\|_{L^{2}_{T}(H^{s+\frac{1}{2}}_{D}(\Omega))}\leq C\|u_{0}\|_{H^{s}_{D}(\Omega)}, \quad \forall u_{0}\in H^{s}_{D}(\Omega).
	\end{equation}
\end{itemize}
\end{theorem}
In the non-trapping setting, the local smoothing estimate can be extended to negative Sobolev exponents.
\begin{theorem}\label{theorem3}
Let $\Omega$ be a non-trapping exterior domain, $\chi \in C^{\infty}_{0}(\mathbb{R}^{d})$, and $s \in [-1,0]$. Then, for any $T > 0$, there exists a constant $C=C(\chi,s,T) > 0$ such that
\begin{equation}\label{eq2}
\| \chi e^{it\Delta} u_0  \|_{L^{2}([0,T]; H^{s+\frac{1}{2}}_{D}(\Omega))} \leq C \, \| u_0 \|_{H^{s}_{D}(\Omega)}
\end{equation}
holds for all $u_0 \in H^{s}_{D}(\Omega)$.    
\end{theorem}	
\begin{remark}
	\begin{itemize}
		\item[(i)] Theorem \ref{theorem00} improves the Kato-type smoothing estimate of Aloui-Khenissi-Robbiano \cite{AKR2012}, which was limited to the range $|s|<\tfrac{1}{2}$. Extending to $s \geq \tfrac{1}{2}$ is crucial for applications to Strichartz estimates without derivative loss. 
	    \item[(ii)] The exterior geometric control condition (EGC) is essential here; without it, the presence of trapped rays prevents any such uniform smoothing effect. 
     \item[(iii)]  To prove the previous results, we rely on \cite{AKR2012} and show that the commutator $[(-\Delta)^{1/2}, \chi]$ acts continuously on the Sobolev space $H^s_D(\Omega)$ for $s\in [-1,1]$.
\item[(iv)] By  Remark \ref{Rem5} below, assuming $\frac{\partial a}{\partial n}=0$ (resp. $\frac{\partial a}{\partial n}=\frac{\partial\chi}{\partial n}=0$) on the boundary extends estimate \eqref{eq00} (resp. \eqref{eq0}) in Theorem \ref{theorem00} to all $s\in [1,2]$. Moreover, if both $\chi$ and $a$ are constant near the boundary, these estimates hold for all $s\ge 0$.

\item[(v)] Theorem \ref{theorem3} improves upon the bound established in \cite{BGT2004} for $s \in [0,1]$. Furthermore, in light of   Remark \ref{Rem5} below, assuming $\chi$ is locally constant near the boundary allows estimate \eqref{eq2} to hold for all $s \ge 0$.
\end{itemize} 
\end{remark}
 To state the Strichartz estimates we need the following assumption.
\begin{Assumption}\label{hyp1}
	Assume that $\mathcal{K}=\displaystyle\bigcup_{j=1}^{N}\mathcal{K}_{j}$ where $(\mathcal{K}_{j})_{j=1}^{N}$ is a collection of strictly convex, compact and pairwise disjoints set, i.e, $\mathcal{K}_{i}\cap \mathcal{K}_{j}=\emptyset$ for all $i\neq j$.
\end{Assumption}
In the following definition we recall the notion of admissible pair.
\begin{definition}
	For $2<p\leq \infty$ and $2\leq q<\infty$. We say that $(p,q)$ is a strictly admissible pair, if $(p,q)$ satisfies
	$$ \dfrac{2}{p}+\dfrac{d}{q}=\dfrac{d}{2}, \; \text{and} \;(p,q)\neq(2,\infty)\; \text{for} \; d=2.$$   
\end{definition}
Our second result is the following.  
\begin{theorem} \label{theorem0}
	Let $d\geq 2$. Suppose $\mathcal{K}\subset \mathbb{R}^d$ is a domain satisfying Assumption \ref{hyp1}, $\Omega =\mathbb{R}^d\setminus \mathcal{K}$ and that $\omega_a$ fulfills the (EGC) condition. 
Then for every $T>0$ and strictly admissible pair $(p,q)$, there exists a constant $C=C(T, p, q) >0$ such that the following statements hold.
	\begin{itemize}
		\item[(i)] The function  $u(t):=e^{tA_{a}}u_{0}$, satisfies
		\begin{equation}\label{1.1}
			\|u\|_{L^{p}_{T}(L^{q}(\Omega))}\leq C\|u_{0}\|_{L^{2}(\Omega)},\quad \forall\, u_{0}\,\in \, L^{2}(\Omega).
		\end{equation}
		\item[(ii)] The function  $\displaystyle v(t):=\int_{0}^{t}e^{(t-\tau)A_{a}}f(\tau)d\tau$ satisfies
		\begin{equation}\label{1.2}
			\|v\|_{L^{p}_{T}(L^{q}(\Omega))}\leq C\|f\|_{L^{1}_{T}(L^{2}(\Omega))},\quad \forall\, f\,\in \, L^{1}_{T}(L^{2}(\Omega)),
		\end{equation}
		and
		\begin{equation}\label{1.11}
			\|v\|_{L^{\infty}_{T}(L^{2}(\Omega))}\leq C\|f\|_{L^{p'}_{T}(L^{q'}(\Omega))},\quad \forall\, f\,\in \, L^{p'}_{T}(L^{q'}(\Omega)).
		\end{equation}
	\end{itemize}
\end{theorem}	
As a consequence of Theorem \ref{theorem0}, we obtain the following result.
\begin{corollary}\label{cor}
    Let $d\geq 3$. Suppose $\mathcal{K}\subset \mathbb{R}^d$ is a domain  satisfying Assumption \ref{hyp1}, $\Omega =\mathbb{R}^d\setminus \mathcal{K}$ and that $\omega_a$ fulfills the (EGC) condition. 
Then for every $T>0$ and strictly admissible pair $(p,q)$ such that $2\leq q< \min(d,\, \frac{2d}{d-2})$, there exists a constant $C=C(T, p, q) >0$ such that the following statements hold.
	\begin{itemize}
		\item[(i)] The function  $u(t):=e^{tA_{a}}u_{0}$ satisfies
		\begin{equation}\label{C1}
			\|u\|_{L^{p}_{T}(W^{1,q}(\Omega))}\leq C\|u_{0}\|_{H^{1}_D(\Omega)},\quad \forall\, u_{0}\,\in \, H^{1}_D(\Omega).
		\end{equation}
		\item[(ii)] The function  $\displaystyle v(t):=\int_{0}^{t}e^{(t-\tau)A_{a}}f(\tau)d\tau$ satisfies
		\begin{equation}\label{C2}
			\|v\|_{L^{p}_{T}(W^{1,q}(\Omega))}\leq C\|f\|_{L^{1}_{T}(H^{1}(\Omega))},\quad \forall\, f\,\in \, L^{1}_{T}(H^{1}_D(\Omega)).
		\end{equation}
			\end{itemize}
\end{corollary}
\begin{remark}\label{remark}
\begin{itemize}
		\item[(i)] Theorem \ref{theorem0} gives, for the first time, Strichartz estimates without derivative loss for the linear regularized Schr\"odinger equation in the exterior of several strictly  convex obstacles. This represents a significant improvement over the previous result of \cite{K2015}, which required a derivative loss.
			\item[(ii)] In comparison, for the unregularized case ($a=0$), Burq-G\'erard-Tzvetkov obtained Strichartz estimates with derivative loss, except in the strictly convex case where Ivanovici \cite{IO2010} managed to remove the loss. Our result shows that the forced smoothing mechanism provides the same level of regularity as in the strictly convex situation.
		\item[(iii)] We can prove the existence of a universal constant $C_1>0$, independent of time, such that for any $T\in (0,1]$, the following uniform estimates hold:
	\begin{equation}
		\|u\|_{L^{p}_{T}(L^{q}(\Omega))}\leq C_{1}\|f\|_{L^{1}_{T}(L^{2}(\Omega))},\quad \forall\, f\,\in \, L^{1}_{T}(L^{2}(\Omega)).
	\end{equation}
		These uniform short-time bounds are particularly valuable for nonlinear applications, since they enable Picard iterations in critical spaces.
		\end{itemize}
\end{remark}
The final part of this work focuses on establishing the well-posedness and analyzing the qualitative properties of solutions to the regularized nonlinear  Schr\"odinger equation $(RNLS)$. To situate our contribution, we first recall existing results for the unregularized case ($a=0$). In the three-dimensional energy-critical setting ($\alpha=4$), Ivanovici \cite{IO2010}, under the assumption that $\mathcal{K}$ is strictly convex, proved local well-posedness in $H^1$ and global well-posedness for small initial data. These results were later extended to general non-trapping domains by Ivanovici and Planchon \cite{IP2010}, and subsequently, Blair, Smith, and Sogge \cite{BSS2012} provided a simplified proof for small-energy data. Turning to the regularized problem, Karmous and Khenissi \cite{KK2020} showed that, under the $(EGC)$ condition, the problem $(RNLS)$ is well-posed in $H^1_D(\Omega)$ for $0<\alpha<\tfrac{2}{d-2}$ and in $L^2(\Omega)$ for $0<\alpha<\tfrac{2}{d}$. Building on the Strichartz estimates established in Theorem \ref{theorem0}, we extend these results by proving local well-posedness of $(RNLS)$ in both the energy space $H^1$ and in $L^2$, for a larger range of nonlinearities than those treated in \cite{KK2020}. 

Throughout this work, by a solution to $(RNLS)$ we mean a function $u(t)$, with $u(t) := u(t,\cdot)$, satisfying the Duhamel formulation
\[
u(t) = e^{itA_a}f - i\lambda\int_{0}^{t} e^{i(t-s)A_a} |u(s)|^\alpha u(s)\,ds.
\]
Our first main result in this direction is stated below, where we use the notation $c_{+} = \max(c, 0)$ for any real number $c$.

\begin{theorem}\label{th2}
Let $d\geq 3$ and let $\Omega \subset \mathbb{R}^d$ be a domain satisfying Hypothesis \ref{hyp1}. Assume that $\omega_a$ satisfies the  (EGC) condition. We consider $q$ satisfies the following:
\begin{itemize}
\item For $d\geq 3$ and $0< \alpha < \min(\dfrac{4}{d-2},\dfrac{2}{(d-4)_{+}})$:
	\begin{equation}\label{eq1}
		\max(\frac{1}{d},\frac{1}{2(\alpha+1)},\frac{1}{2}-\frac{1}{d},\frac{1}{2}-\frac{2}{d(\alpha+1)})< \frac{1}{q}< \min(\frac{1}{2(\alpha+1)}+\frac{1}{d},\frac{1}{2},\frac{1}{2(\alpha+1)}+\frac{\alpha}{d(\alpha+1)}),
	\end{equation}
\item For $3\leq d\leq 6$ and $ \alpha=\dfrac{4}{d-2}$:
	$\dfrac{1}{q}=\dfrac{1}{2}-\dfrac{2}{d(\alpha+1)}$.
\end{itemize}
Let $p>2$ be such that $(p,q)$ forms an admissible pair. Then, for every initial data $u_{0}\in H^{1}_{0}(\Omega)$, there exist $T_{\max}(u_0)>0$ such that the regularized nonlinear  Schr\"odinger equation $(RNLS)$ admit a unique solution $u \in C([0,T_{\max}(u_0)), H^{1}_{D}(\Omega))\cap L^{p}_{loc}([0,T_{\max}(u_0)),W^{1,q}(\Omega))$.
	Moreover, we have the following assertions
	\begin{itemize}
			\item[(i)] (Strichartz Regularity) For all admissible pair $(\tilde{p},\tilde{q})$ such that $2\leq \tilde{q}<d$, $u\in L^{\tilde{p}}_{T}(W^{1,\tilde{q}}(\Omega))$ for all $0<T<T_{\max}(u_0)$.
 \item [(ii)](Local Regularity) $u\in L^{2}_{T}(H^{\frac{3}{2}}_{D,loc}(\Omega))$ for all $0<T<T_{\max}(u_0)$.
 \item[(iii)](Blow-up Criterion) If  $0< \alpha < \min(\dfrac{4}{d-2},\dfrac{2}{(d-4)_{+}})$ and $T_{\max} (u_0)< \infty$, then $\displaystyle\lim_{t\to T_{\max}(u_0)}\|u(t)\|_{H^1_D}=\infty$. More precisely, there exists a constant $C > 0$ such that
		$$\dfrac{C}{(T_{\max}(u_0)-t)^{\delta}}< \|u(t)\|_{H^{1}_{D}(\Omega)}, $$ 
		where $\delta=\frac{1}{\alpha}(1-\frac{\alpha+1}{p})>0$.
				\item[(iv)] (Unconditional Uniqueness) If $\alpha<\frac{2}{d-2}$ then the solution $u$ is unique in $C([0,T_{\max}(u_0)),H^{1}_{D}(\Omega))$.
		\end{itemize}
\end{theorem}
\begin{remark}
	\begin{itemize}
\item[(i)] For $d\geq 3$, the assumption $\alpha < \min\left(\frac{4}{d-2}, \frac{2}{(d-4)_{+}}\right)$ in the previous theorem ensures the existence of an exponent $q$ satisfying the constraints in \eqref{eq1}.
\item[(ii)] For $3\leq d\leq 6$	the range of nonlinearities allowed here, namely $\alpha < \min\left(\tfrac{4}{d-2}, \tfrac{2}{(d-4)_+}\right)$, coincides with the subcritical regime for the energy space.
\item[(iii)] The preceding theorem refines the result of \cite{KK2020}, extending the admissible range of $\alpha$ beyond $\tfrac{2}{d-2}$.
\end{itemize}
\end{remark}
We next prove the well-posedness of the problem in $L^2(\Omega)$.
\begin{theorem}\label{th3}
Let $d\geq 2$ and let $\Omega \subset \mathbb{R}^d$ be a domain that satisfies Hypothesis \ref{hyp1}. Suppose that $\omega_a$ fulfills the  (EGC)  condition and that	
$$0< \alpha<\min(\frac{4}{d},\frac{2}{(d-2)_+}),$$
or
$$d=2,3 \quad \text{and}\quad \alpha=\frac{4}{d}.$$
Let $p>2$ be such that $(p,q:=2(\alpha+1))$ is an admissible pair. Then, for any initial data $u_{0}\in L^{2}(\Omega)$, there exists $T_{\max}(u_0)>0$ and $u\in C([0,T_{\max}(u_0)), L^{2}(\Omega))\cap L^{p}_{loc}([0,T_{\max}(u_0)),L^{q}(\Omega))$ solution to the non-linear regularized Schr\"odinger equation $(RNLS)$.	Moreover, we have the following assertions
	\begin{itemize}
			\item[(i)] (Strichartz Regularity) For all admissible pair $(\tilde{p},\tilde{q})$, $u\in L^{\tilde{p}}_{T}(L^{\tilde{q}}(\Omega))$ for all $0<T<T_{\max}(u_0)$.
		\item [(ii)](Local Regularity)  $u\in L^{2}_{T}(H^{\frac{1}{2}}_{loc}(\Omega))$ for all $0<T<T_{\max}(u_0)$.
		\item[(iii)] (Blow-up Criterion) If $T_{\max} < \infty$, then $\displaystyle\lim_{t\to T_{\max}(u_0)}\|u(t)\|_{L^2(\Omega)}=\infty$. More precisely, there exists a constant $C > 0$ such that
		$$\frac{C}{(T_{\max}(u_0)-t)^{\delta}}< \|u(t)\|_{L^{2}(\Omega)}, $$
		where $\delta=\frac{1}{\alpha}(1-\frac{\alpha+1}{p})>0$.
		\item[(iv)] (Global existence) If $\lambda\in \mathbb{R}$, then, $u$ is a global solution,  i.e., $T_{\max}(u_0)=\infty$.
	\end{itemize}
\end{theorem}
\begin{remark}
	\begin{itemize}
\item[(i)] For $2\leq d\leq 4$, the condition $\alpha < \min\left(\tfrac{4}{d}, \tfrac{2}{(d-2)_+}\right)$ corresponds to the $L^2$-subcritical range.
 \item[(ii)]   The preceding theorem improves upon the result of \cite{KK2020} by establishing well-posedness for a broader range of $\alpha$ than the previous threshold of $\tfrac{2}{d}$.
\end{itemize}
\end{remark}
The outline of this paper is as follows. In Section 2, we prove Theorem \ref{theorem00}. The main argument involves proving the boundedness of the commutator $[(-\Delta)^{1/2}, \chi]$ on the Sobolev space $H^s_D(\Omega)$. This is achieved by combining the Helffer-Sj\"ostrand functional calculus with a Paley-Littlewood decomposition. Section 3 is devoted to the proof of Theorem \ref{theorem0}, which combines the result of Ivanovici with the $H^{1/2}$-smoothing effect. In Section 4, we establish Theorem \ref{th2} using a fixed point argument and Strichartz estimates. In Section 5, we apply similar arguments to prove Theorem \ref{th3}. Finally, a characterization of the spaces $H^s_D(\Omega)$ in terms of standard Sobolev spaces and boundary trace operators is provided in the appendix.

\section{Kato-smoothing estimate}
This section is devoted to proving Theorems \ref{theorem00} and  \ref{theorem3}. The argument makes use of the following result.
\begin{proposition}\label{Lemma2}
Let $s\in [-1,1]$ and  $\chi\in C_0^{\infty}(\overline{\Omega})$. Then, we have 
	\begin{equation}\label{Lemma}
		\|[(-\Delta_{D})^{\frac{1}{2}},\chi]u\|_{H^{s}_{D}(\Omega)}\leq C\|u\|_{H^{s}_{D}(\Omega)},\quad \forall\, u\in \,H^{s}_{D}(\Omega).
	\end{equation}
\end{proposition}
The proof of this proposition requires the following lemma.
\begin{lemma}\label{Lemma1}
	Let $\phi\in C^{\infty}_{0}([0,\infty[)$ and $\chi\in C^{\infty}_{0}(\overline{\Omega})$. Then, we have
	\begin{equation}\label{E1}
		\|[\chi,\phi(-h^{2}\Delta_{D})]u\|_{L^{2}(\Omega)}\lesssim Ch\|u\|_{L^{2}(\Omega)},
	\end{equation}
	and
	\begin{equation}\label{F1}
		\|(-h^{2}\Delta_{D})^{\frac{1}{2}}\phi(-h^{2}\Delta_{D}) u\|_{L^{2}(\Omega)}\leq C\|u\|_{L^{2}},
	\end{equation}
	For every $0< h\leq 1$ and $u\in L^{2}(\Omega)$.
\end{lemma}
\begin{proof}
Let us recall the Helffer-Sj\"ostrand formula (see, e.g., Zworski~\cite{ZW2012} or Davies~\cite{BD2010}). 
For a smooth cutoff function $\varphi \in C_0^\infty(\mathbb{R})$ satisfying $\varphi \equiv 1$ near $0$, and a suitably chosen sequence of positive parameters $(\alpha_k)_{k \ge 0}$ growing sufficiently fast, an almost-analytic extension $\tilde{\phi} \in C_0^\infty(\mathbb{R}^2)$ of $\phi \in C_0^\infty(\mathbb{R})$ is defined by
\[
\tilde{\phi}(t, \sigma) = \sum_{k=0}^{\infty} \frac{(i\sigma)^k}{k!} \phi^{(k)}(t) \varphi(\alpha_k \sigma), \quad (t, \sigma) \in \mathbb{R}^2.
\]
The sequence $(\alpha_k)_{k \ge 0}$ ensures the convergence of the series in $C_0^\infty(\mathbb{R}^2)$. With this construction, for every $N \in \mathbb{N}$, there exists a constant $C_N > 0$ such that
\[
|\bar{\partial} \tilde{\phi}(t, \sigma)| \le C_N |\sigma|^N, \quad \text{where } \bar{\partial} := \frac{1}{2}(\partial_{t} + i \partial_\sigma).
\]
In other words, $|\bar{\partial}\tilde{\phi}(t, \sigma)| = \mathcal{O}(|\sigma|^\infty)$ as $\sigma \to 0$. 

Identifying $(t, \sigma)$ with $z = t + i\sigma \in \mathbb{C}$, the Helffer-Sj\"ostrand formula represents $\phi(-h^2\Delta_D)$ as:
\[
\phi(-h^2\Delta_D) = -\frac{1}{\pi} \int_{\mathbb{R}^2} \bar{\partial}\tilde{\phi}(z) \left( z - h^2\Delta_D \right)^{-1} dtd\sigma.
\]
 This formula is independent of the choice of the sequence $(\alpha_k)$ and the cutoff function $\varphi$.

Moreover, there exists $C>0$ such that for any $z\in\mathbb{C}$ such that $Im(z)\neq 0$, any $h\in]0,1]$ and any solution $u\in H^{1}_{0}(\Omega)$ of the problem $zu-h^{2}\Delta_{D} u=f\in L^{2}(\Omega)$ we have 
\begin{equation}\label{Pe}
	\|h^{2}\Delta_{D} u\|_{L^{2}(\Omega)}^{2}+\sum_{j=1}^{d}\|h\partial_{j}u\|_{L^{2}(\Omega)}^{2}+\|u\|^{2}_{L^{2}(\Omega)}\leq C\dfrac{1+|z|^{2}}{|Im(z)|^{2}}\|f\|_{L^{2}(\Omega)}^{2}.
\end{equation}
For more details see \cite[Lemma A.22]{RZ2009} .

We now turn to the proof of estimate \eqref{E1}. Applying the Helffer-Sj\"ostrand formula, we obtain
	\begin{align*}
		[\chi,\phi(-h^{2}\Delta)]g&=-\frac{1}{\pi}\int_{\mathbb{R}^{2}}\bar{\partial}\tilde{\phi}(t + i \sigma)[\chi,(t + i \sigma-h^{2}\Delta)^{-1}]gdtd\sigma\\
		&=\frac{1}{\pi}\int_{\mathbb{R}^{2}}\bar{\partial}\tilde{\phi}(t + i \sigma)(t + i \sigma-h^{2}\Delta)^{-1}[\chi,(t + i \sigma-h^{2}\Delta)](t + i \sigma-h^{2}\Delta)^{-1}gdtd\sigma\\
		&=\frac{1}{\pi}h^{2}\int_{\mathbb{R}^{2}}\bar{\partial}\tilde{\phi}(t + i \sigma)(t + i \sigma-h^{2}\Delta)^{-1}\tilde{\chi}(t + i \sigma-h^{2}\Delta)^{-1}gdtd\sigma\\&\,+\frac{1}{\pi}h\sum_{j=1}^{d}\int_{\mathbb{R}^{2}}\bar{\partial}\tilde{\phi}(t + i \sigma)(t + i \sigma-h^{2}\Delta)^{-1}\chi_{j}h\partial_{j}(t + i \sigma-h^{2}\Delta)^{-1}gdtd\sigma,
	\end{align*}
	where $\tilde{\chi}=(\Delta\chi)$, $\chi_{j}=\partial_{j}\chi$ are compactly supported. Using this representation together with estimate \eqref{Pe}, we deduce
	\begin{align*}
		\|[\chi,\phi(-h^{2}\Delta)]g\|_{L^{2}(\Omega)}&\leq \frac{1}{\pi}h^{2}\int_{\mathbb{R}^{2}}|\bar{\partial}\tilde{\phi}(t + i \sigma)|\|(t + i \sigma-h^{2}\Delta)^{-1}\tilde{\chi}(t + i \sigma-h^{2}\Delta)^{-1}g\|_{L^{2}(\Omega)}dtd\sigma\\&+\frac{1}{\pi}h\sum_{j=1}^{d}\int_{\mathbb{R}^{2}}|\bar{\partial}\tilde{\phi}(t + i \sigma)|\|(t + i \sigma-h^{2}\Delta)^{-1}\chi_{j}h\partial_{j}(t + i \sigma-h^{2}\Delta)^{-1}g\|_{L^{2}(\Omega)}dtd\sigma\\
		&\leq Ch\|g\|_{L^{2}(\Omega)}\int_{\mathbb{R}^{2}}|\bar{\partial}\tilde{\phi}(t + i \sigma)|\dfrac{1+|t + i \sigma|^{2}}{|\sigma|^{2}}dtd\sigma\\
		&\leq Ch\|g\|_{L^{2}(\Omega)}
	\end{align*}
The proof of \eqref{E1} is now complete. To establish \eqref{F1}, we proceed in a similar manner.
	\begin{align*}
		\|(-h^{2}\Delta)^{\frac{1}{2}}\phi(-h^{2}\Delta) u\|_{L^{2}(\Omega)}^{2}&=|((-h^{2}\Delta)\phi(-h^{2}\Delta)u,\phi(-h^{2}\Delta)u)|\\
		&\leq \|h\nabla\phi(-h^{2}\Delta)u\|_{L^{2}(\Omega)}^{2}\\
		&\leq \sum_{j=1}^{d}\|h\partial_{j}\phi(-h^{2}\Delta)u\|_{L^{2}(\Omega)}^{2}\\
		&\leq C\sum_{j=1}^{d}\int_{\mathbb{R}^{2}}|\bar{\partial}\tilde{\phi}(t + i \sigma)|\|h\partial_{j}(t + i \sigma-h^{2}\Delta)^{-1}u\|_{L^{2}(\Omega)}^{2}dtd\sigma\\
		&\leq C\sum_{j=1}^{d}\int_{\mathbb{R}^{2}}|\bar{\partial}\tilde{\phi}(t + i \sigma)|\|h\partial_{j}(t + i \sigma-h^{2}\Delta)^{-1} u\|_{L^{2}(\Omega)}^{2}dtd\sigma\\
		&\leq C\| u\|_{L^{2}(\Omega)}^{2}\sum_{j=1}^{d}\int_{\mathbb{R}^{2}}|\bar{\partial}\tilde{\phi}(t + i \sigma)|\dfrac{1+|t + i \sigma|^{2}}{|\sigma|^{2}}dtd\sigma\\
		&\leq C\| u\|_{L^{2}(\Omega)}^{2}.
	\end{align*}
This concludes the proof of \eqref{F1}.
\end{proof}
\begin{proof}[Proof of Proposition \ref{Lemma2}]
Let's recall the Paley-Little-wood decomposition. Consider a smooth, compactly supported function $\phi\in C^{\infty}_{0}([0,\infty))$ that is non-increasing and satisfies	 
	$$\phi(t)=1\quad \text{ if } t\leq \frac{1}{2},\text{ and }\phi(t)=0\text{ if }t\geq 1. $$
	Define the auxiliary function $\psi$ by $$\psi(t)=\phi(4^{-1}t)-\phi(t).$$
	This function $\psi$ has the following properties:
	\begin{itemize}
	\item	$\psi(t)=0 \text{ if }t\in [0,\frac{1}{2}]\cup [4,\infty ),$
	\item $0\leq \psi (t)\leq 1,\quad t\geq0.$
	\end{itemize}
	Moreover, the functions $\phi$ and $\{\psi(2^{-2n}t)\}_{n\geq 0}$ form a partition of unity:	$$1=\phi(t)+\sum_{n\geq0}\psi(2^{-2n}t).$$

Let $h_{-1}=1$, $h_n=2^{-n}$ for $n\ge0$, and
\[
\Delta_{-1}=\phi(-\Delta_D),\qquad \Delta_n=\psi(-h_n^2\Delta_D)\quad(n\ge0).
\]
By the functional calculus,
\begin{equation}\label{eq:qo}
\mathrm{Id}=\sum_{n\ge-1}\Delta_n\ \ \text{(strong convergence)},\qquad
\sum_{n\ge-1}\|\Delta_nw\|^2\le\|w\|^2\quad(w\in L^2(\Omega)),
\end{equation}
where we write $\|\cdot\|=\|\cdot\|_{L^2(\Omega)}$. We set $A=(-\Delta_D)^{1/2}$. Then $D(A)=H^1_0(\Omega)$ and $\|Aw\|=\|\nabla w\|$ for $w\in H^1_0(\Omega)$. Set $\lambda_n=2^n/\sqrt2$ and $\mu_n=2^{n+1}$ for $n\ge0$, and $\lambda_{-1}=0$, $\mu_{-1}=1$.
Since $\Delta_n=\mathbf 1_{[\lambda_n,\mu_n]}(A)\Delta_n$, then for every $w\in L^2(\Omega)$,  $w_n:=\Delta_n w$ lies in $D(A^\infty)$ and
\begin{equation}\label{eq:spec}
\|A^kw_n\|\le\mu_n^k\|w_n\|\ \ (k\ge0),\qquad
\|A^{-k}w_n\|\le\lambda_n^{-k}\|w_n\|\ \ (k\ge0,\ n\ge0).
\end{equation}
Here, for $n\ge0$, $A^{-k}\Delta_n$ is defined by the functional calculus, since the function
$a\mapsto a^{-k}\mathbf 1_{[\lambda_n,\mu_n]}(a)$ is bounded by $\lambda_n^{-k}$. No spectral gap at $0$
is used: only $\Delta_{-1}$ contains the bottom of the spectrum, and $A$ is never inverted on it.

Let's now prove \eqref{Lemma} for $s=0$.
\medskip

\noindent\textbf{Step 1: reduction by duality.}
Let $u,v\in L^2(\Omega)$ have compact spectral support, i.e.\ $u=\mathbf 1_{[0,N]}(A)u$ and
$v=\mathbf 1_{[0,N]}(A)v$ for some $N$. Such $u$ are dense in $L^2(\Omega)$ and belong to $D(A^\infty)$.
Only finitely many $\Delta_nu$, $\Delta_mv$ are nonzero. Setting $T=[A,\chi]$, $u_n=\Delta_nu$ and $v_m=\Delta_mv$, then by \eqref{eq:qo} we have
\[
\langle Tu,v\rangle=\sum_{n,m\ge-1}I_{m,n},\qquad (\text{finite sum}),
\]
where $I_{m,n}:=\langle Tu_n,v_m\rangle$. It suffices to prove
\begin{equation}\label{eq:key}
|I_{m,n}|\le C\,2^{-|m-n|}\,\|u_n\|\,\|v_m\|\qquad\text{for all }m,n\ge-1 .
\end{equation}
Indeed, put $x_n=\|u_n\|$, $y_m=\|v_m\|$ and $a_k=2^{-|k|}$. By the
Cauchy--Schwarz inequality, we have,
\[
|\langle Tu,v\rangle|\le C\sum_{m,n}a_{m-n}x_ny_m
\le C\Big(\sum_{m,n}a_{m-n}x_n^2\Big)^{\frac12}\Big(\sum_{m,n}a_{m-n}y_m^2\Big)^{\frac12}
\le 3C\,\|u\|\,\|v\|.
\]
Hence $\|Tu\|\le C\|u\|$ on a dense set, and $[A,\chi]$ extends uniquely to a bounded operator on
$L^2(\Omega)$ with the same constant.

\medskip
\noindent\textbf{Step 2: near-diagonal terms, $|m-n|\le2$.}
Since $1\le4\cdot2^{-|m-n|}$, it suffices to show $|I_{m,n}|\le C\|u_n\|\|v_m\|$.

\emph{Case $n\le1$.} By \eqref{eq:spec},
$\|Tu_n\|\le C(\|u_n\|+\|Au_n\|)\le C(1+\mu_n)\|u_n\|\le 5C\|u_n\|$, since $\mu_n\le 4$ for $n\le 1$.
Hence $|I_{m,n}|\le\|Tu_n\|\|v_m\|\le C\|u_n\|\|v_m\|$.

\emph{Case $n\ge2$} (so $m\ge n-2\ge0$, and both $\Delta_n,\Delta_m$ are of $\psi$-type).
Let $\tilde\psi\in C_0^\infty((0,\infty))$ with $0\le\tilde\psi\le1$ and $\tilde\psi=1$ on $[\tfrac12,4]$, and set
$\tilde\Delta_k=\tilde\psi(-h_k^2\Delta_D)$. Then $\tilde\Delta_nu_n=u_n$ and $\tilde\Delta_mv_m=v_m$, so
$I_{m,n}=\langle\tilde\Delta_mTu_n,v_m\rangle$. Since $u_n=\tilde\Delta_nu_n$,
\[
Tu_n=[A\tilde\Delta_n,\chi]u_n+A[\chi,\tilde\Delta_n]u_n ,
\]
which follows from $A\chi\tilde\Delta_n=A\tilde\Delta_n\chi+A[\chi,\tilde\Delta_n]$. Let
$\varphi(t)=t^{1/2}\tilde\psi(t)$; it belongs to $C_0^\infty([0,\infty))$ because $\tilde\psi$ vanishes
near $0$. Then $A\tilde\Delta_k=h_k^{-1}\varphi(-h_k^2\Delta_D)$. Therefore:
\begin{itemize}
\item by \eqref{E1} applied to $\varphi$,
$\|[A\tilde\Delta_n,\chi]\|=h_n^{-1}\|[\varphi(-h_n^2\Delta_D),\chi]\|\le C$;
\item by \eqref{F1}, $\|\tilde\Delta_mA\|=h_m^{-1}\|\varphi(-h_m^2\Delta_D)\|\le Ch_m^{-1}\le4Ch_n^{-1}$
(here $m\le n+2$ is used), and by \eqref{E1}, $\|[\chi,\tilde\Delta_n]\|\le Ch_n$. Hence
$\|\tilde\Delta_mA[\chi,\tilde\Delta_n]\|\le C$.
\end{itemize}
Since $\|\tilde\Delta_m\|\le1$, we get $|I_{m,n}|\le C\|u_n\|\|v_m\|$.

\medskip
\noindent\textbf{Step 3: off-diagonal terms, $|m-n|\ge3$.}

\emph{(a) Case $m\ge n+3$.} Put $f=u_n$ and $g=v_m$. Since $m\ge2$, $\lambda_m>0$. Let
$g_k=A^{-k}g\in D(A^\infty)$, so that $g_k=Ag_{k+1}$ and $g_0=g$. For $F\in D(A^\infty)$, we have $\chi F\in H^2\cap H^1_0=D(A^2)$ and
$\chi AF\in H^1_0=D(A)$. Thus $TF=A(\chi F)-\chi AF\in D(A)$, and
\begin{equation}\label{eq:sylv}
ATF+TAF=A^2(\chi F)-\chi A^2F=-\Delta(\chi F)+\chi\Delta F=RF,
\end{equation}
where $R:=[A^2,\chi]=-2\nabla\chi\cdot\nabla-\Delta\chi$. Then we deduce  by  self-adjointness of $A$,
\[
\langle TF,AG\rangle=\langle ATF,G\rangle=\langle RF,G\rangle-\langle TAF,G\rangle,
\]
for all $F,G\in D(A^\infty)$. Taking $F=A^kf$ and $G=g_{k+1}$ gives
\[
\langle TA^kf,g_k\rangle=\langle RA^kf,g_{k+1}\rangle-\langle TA^{k+1}f,g_{k+1}\rangle .
\]
Iterating, for every $N\ge1$,
\[
\langle Tf,g\rangle=\sum_{k=0}^{N-1}(-1)^k\langle RA^kf,g_{k+1}\rangle+(-1)^N\langle TA^Nf,g_N\rangle .
\]
Using that $\|RF\|\le C(\|F\|+\|AF\|)$ and by  \eqref{eq:spec}, we obtain
\[
|\langle RA^kf,g_{k+1}\rangle|\le C(1+\mu_n)\frac{\mu_n^k}{\lambda_m^{k+1}}\|f\|\|g\|,\qquad
|\langle TA^Nf,g_N\rangle|\le C(1+\mu_n)\,r^N\|f\|\|g\|,
\]
where $r=\mu_n/\lambda_m=2^{\,n-m+3/2}\le2^{-3/2}<1$. Letting $N\to\infty$ and using
$1+\mu_n\le2\mu_n=2^{n+2}$ (valid for $n\ge-1$),
\[
|I_{m,n}|\le C\,\frac{1+\mu_n}{\lambda_m}\,\frac1{1-r}\,\|f\|\|g\|\le C\,2^{\,n-m}\|u_n\|\|v_m\| .
\]

\emph{(b) Case $n\ge m+3$.} Since $\chi$ is real and $f,g,\chi f,\chi g\in D(A)$,
\[
\langle Tf,g\rangle=\langle\chi f,Ag\rangle-\langle Af,\chi g\rangle
=\langle f,\chi Ag\rangle-\langle f,A\chi g\rangle=-\langle f,Tg\rangle=-\overline{\langle Tg,f\rangle}.
\]
Applying (a) with the roles of $f$ and $g$ exchanged yields
$|I_{m,n}|\le C\,2^{m-n}\|u_n\|\|v_m\|$.

\medskip
Steps 3 and 4 prove \eqref{eq:key}, and Step 2 gives
\[
\|[(-\Delta_D)^{1/2},\chi]u\|_{L^2(\Omega)}\le C\|u\|_{L^2(\Omega)}\qquad\forall\,u\in L^2(\Omega).
\]
	This completes the proof for $s=0$.
	
	We now extend the result to $s=1$. By the definition of the $H_D^{1}-$norm,
		\begin{align*}
			\|[(-\Delta)^{\frac{1}{2}},\chi]u\|_{H^{1}_{D}(\Omega)}&\leq C(\|(-\Delta)^{\frac{1}{2}}[(-\Delta)^{\frac{1}{2}},\chi]u\|_{L^{2}(\Omega)}+\|[(-\Delta)^{\frac{1}{2}},\chi]u\|_{L^{2}(\Omega)}).
		\end{align*}
The second term is already handled by the $s=0$ case. For the first term, we perform a careful commutator decomposition
		\begin{align*}
			(-\Delta)^{\frac{1}{2}}[(-\Delta)^{\frac{1}{2}},\chi]u&=(-\Delta)^{\frac{1}{2}}(-\Delta)^{\frac{1}{2}}\chi u-(-\Delta)^{\frac{1}{2}}\chi(-\Delta)^{\frac{1}{2}}u\\
			&=-\Delta(\chi u)-[(-\Delta)^{\frac{1}{2}},\chi](-\Delta)^{\frac{1}{2}}u-\chi (-\Delta) u\\
			&=[-\Delta,\chi]u-[(-\Delta)^{\frac{1}{2}},\chi](-\Delta)^{\frac{1}{2}}u.
		\end{align*}
		Consequently, we obtain
		\begin{align*}
			\|(-\Delta)^{\frac{1}{2}}[(-\Delta)^{\frac{1}{2}},\chi]u\|_{L^{2}(\Omega)}&\lesssim \|[-\Delta,\chi]u\|_{L^{2}(\Omega)}+\|[(-\Delta)^{\frac{1}{2}},\chi](-\Delta)^{\frac{1}{2}}u\|_{L^{2}(\Omega)}\\
			&\lesssim \|(-\Delta\chi) u\|_{L^{2}(\Omega)}+\|\nabla\chi \cdot \nabla u\|_{L^{2}(\Omega)}+\|(-\Delta)^{\frac{1}{2}}u\|_{L^{2}(\Omega)}\\
            &\lesssim \|u\|_{H^{1}_{D}(\Omega)}.
		\end{align*}
		This proves the case $s=1$.
    
    For the general case $s \in [0,1]$, an interpolation argument applies. Since the commutator $[(-\Delta_D)^{1/2}, \chi]$ acts boundedly on the endpoints $L^{2}(\Omega)$ and $H^{1}_{D}(\Omega)$, applying real interpolation via \eqref{H^s_D_interpolation} yields its boundedness on $H^{s}_{D}(\Omega)$ for all $s \in [0, 1]$. The case $s \in [-1, 0]$ follows by a standard duality argument, concluding the proof of Proposition \ref{Lemma1}.
\end{proof}
\begin{remark}\label{Rem5}
 \begin{itemize}
     \item[(i)] Under the Neumann boundary condition $\frac{\partial \chi}{\partial n} = 0$ on $\partial\Omega$, Proposition \ref{CaractérisationH^s_D} guarantees that the commutator $[\Delta, \chi]$ is bounded from $H^2_D(\Omega)$ to $H^1_D(\Omega)$. Consequently, $[(-\Delta)^{1/2}, \chi]$ defines a continuous operator on $H^2_D(\Omega)$. By real interpolation, this continuity extends to $H^s_D(\Omega)$ for any $s \in [1, 2]$.
     \item[(ii)] If $\chi$ is locally constant in a neighborhood of the boundary $\partial\Omega$, Proposition \ref{CaractérisationH^s_D} implies that the commutator $[\Delta, \chi]$ is bounded from $H^{2N}_D(\Omega)$ into $H^{2N-1}_D(\Omega)$ for every $N \in \mathbb{N}^*$. Consequently, $[(-\Delta)^{1/2}, \chi]$ defines a continuous operator on $H^s_D(\Omega)$ for all $s \ge 0$.
 \end{itemize}   
\end{remark}
\begin{proof}[Proof of Theorem \ref{theorem00}]
We first prove that, for $T>0$ and $s\in[0,1]$, we have
        $$\sup_{t\in[0,T]}\|u(t)\|_{H^{s}_{D}(\Omega)}\leq C(T) \|u_{0}\|_{H^{s}_{D}(\Omega)}.$$
       For the case $s=0$, since $A_a$ is maximal dissipative, we have
       $$\sup_{t\in[0,T]}\|e^{tA_a}u_{0}\|_{L^{2}(\Omega)}\leq \|u_{0}\|_{L^{2}(\Omega)}.$$
When $s=1$, it follows from the definition of the $H_D^{1}(\Omega)$-norm that
        $$\|e^{tA_a}u_{0}\|_{H^{1}_{D}(\Omega)}\leq \|(-\Delta)^{\frac{1}{2}} e^{tA_a}u_{0}\|_{L^{2}(\Omega)}+\|e^{tA_a}u_{0}\|_{L^{2}(\Omega)}.$$
     The second term follows from the case $s=0$. For the first term, let
	\[
	v=(-\Delta_D)^{\frac{1}{2}} u.
	\]
	Then $v$ satisfies
	\[
	\partial_tv-A_av+
	[(-\Delta_D)^{\frac{1}{2}},a(-\Delta_D)^{\frac12}a]u=0.
	\]
	Multiplying by $\overline v$, integrating over $\Omega$, and taking the
	real part, we obtain
	\[
	\begin{aligned}
		\frac12\partial_t\|v(t)\|_{L^2(\Omega)}^2
		=&\operatorname{Re}(i\Delta_Dv,v)_{L^2(\Omega)}
		-\operatorname{Re}(a(-\Delta_D)^{\frac12}av,v)_{L^2(\Omega)}
		\\
		&-\operatorname{Re}
		([(-\Delta_D)^{\frac{1}{2}},a(-\Delta_D)^{\frac12}a]u,v)_{L^2(\Omega)} .
	\end{aligned}
	\]
	Using the commutator identity
	\[
	[(-\Delta_D)^{\frac{1}{2}},a(-\Delta_D)^{\frac12}a]
	=
	[(-\Delta_D)^{\frac{1}{2}},a](-\Delta_D)^{\frac12}a
	+a(-\Delta_D)^{\frac12}[(-\Delta_D)^{\frac{1}{2}},a],
	\]
	we obtain
	\begin{align*}
		\frac12\partial_t\|v(t)\|_{L^2(\Omega)}^2
		=&-\|(-\Delta_D)^{\frac14}av\|_{L^2(\Omega)}^2\\
		&-\operatorname{Re}
		([(-\Delta_D)^{\frac{1}{2}},a](-\Delta_D)^{\frac12}au,v)_{L^2(\Omega)}
		\\
		&-\operatorname{Re}
		(a(-\Delta_D)^{\frac12}[(-\Delta_D)^{\frac{1}{2}},a]u,v)_{L^2(\Omega)}.
	\end{align*}
	This implies that
	\[\frac12\partial_t\|v(t)\|_{L^2(\Omega)}^2\leq -\operatorname{Re}
	([(-\Delta_D)^{\frac{1}{2}},a](-\Delta_D)^{\frac12}au,v)_{L^2(\Omega)}
	\\
	-\operatorname{Re}
	(a(-\Delta_D)^{\frac12}[(-\Delta_D)^{\frac{1}{2}},a]u,v)_{L^2(\Omega)}.\]
	Using Proposition \ref{Lemma2} for $s=0$, the first commutator term is treated as follows
	\begin{align*}
		\left|
		\operatorname{Re}
		([(-\Delta_D)^{\frac{1}{2}},a](-\Delta_D)^{\frac12}au,v)_{L^2(\Omega)}
		\right|
		&\leq
		\|[(-\Delta_D)^{\frac{1}{2}},a](-\Delta_D)^{\frac12}au\|_{L^2(\Omega)}
		\|v\|_{L^2(\Omega)}
		\\
		&\lesssim
		\|(-\Delta_D)^{\frac12}au\|_{L^{2}(\Omega)}
		\|v\|_{L^2(\Omega)}
		\\
		&\lesssim
		\|u\|_{H_D^{1}(\Omega)}^2 .
	\end{align*}
	Similarly, by Proposition \ref{Lemma2} for $s=1$, we obtain
	\begin{align*}
		\left|
		\operatorname{Re}
		(a(-\Delta_D)^{\frac12}[(-\Delta_D)^{\frac{1}{2}},a]u,v)_{L^2(\Omega)}
		\right|
		&\lesssim
		\|[(-\Delta_D)^{\frac{1}{2}},a]u\|_{H_D^1(\Omega)}
		\|v\|_{L^2(\Omega)}
		\\
		&\lesssim
		\|u\|_{H_D^{1}(\Omega)}^2 .
	\end{align*}
	Therefore,
	\[
	\partial_t\|u(t)\|_{H_D^{1}(\Omega)}^2
	\lesssim
	\|u(t)\|_{H_D^{1}(\Omega)}^2 .
	\]
	By Grönwall's Lemma,
	\[
	\|u(t)\|_{H_D^{1}(\Omega)}^2
	\lesssim
	e^{Ct}\|u_0\|_{H_D^{1}(\Omega)}^2 .
	\]
    Consequently,	
    \[
    \sup_{t\in[0,T]}\|u(t)\|_{H_D^{1}(\Omega)}
    \leq C(T)\|u_0\|_{H_D^{1}(\Omega)},
    \]
    where $C(T)=C_{1}e^{CT}$ for some constant $C,\, C_{1}>0$.
    Since $A_a ^{\star} = i\Delta-a(x)(-\Delta)^{\frac{1}{2}}a(x)$, then as previously we obtain 
    \[
    \sup_{t\in[0,T]}\|e^{tA_{a}^{\star}}u_0\|_{H_D^{1}(\Omega)}
    \leq C(T)\|u_0\|_{H_D^{1}(\Omega)},
    \]
    Arguing by duality, we deduce that
    \[
    \sup_{t\in[0,T]}\|u(t)\|_{H_D^{-1}(\Omega)}
    \leq C(T)\|u_0\|_{H_D^{-1}(\Omega)},
    \]
     Finally, by interpolation for $s\in[-1,1]$, we obtain
     \[
    \sup_{t\in[0,T]}\|u(t)\|_{H_D^{s}(\Omega)}
    \leq C(T)\|u_0\|_{H_D^{s}(\Omega)},
    \]

Now we turn to prove $(ii)$. The case $s=0$ of estimate \eqref{eq0} follows directly from Theorem 1.2 in \cite{AKR2012}. In the case $s=1$, we argue as follows. Let $u_{0}\in H^{1}_{D}(\Omega)$, and $u$ be the solution to the regularized Schr\"odinger equation
 		$$(RLS)\left\{\begin{array}{lcr}
			i\partial_{t}u-\Delta u+i a(x)(-\Delta)^{\frac{1}{2}}a(x)u=0 \;& \;\mathbb{R}\times\Omega,&\\
			u=0 &\mathbb{R}\times\partial\Omega&\\
			u(0,.)= u_{0} \;&\; \Omega,&
		\end{array}\right.\\$$
   We begin with the estimate 
		\begin{align*}
			\|\chi u\|_{L^{2}_{T}(H^{\frac{3}{2}}_{D}(\Omega))}&\leq C\|(-\Delta)^{\frac{1}{2}}\chi u\|_{L^{2}_{T}(H^{\frac{1}{2}}_{D}(\Omega))}+\|\chi u\|_{L^{2}_{T}(H^{\frac{1}{2}}_{D}(\Omega))}\\
			&\leq C\|\chi(-\Delta)^{\frac{1}{2}} u\|_{L^{2}_{T}(H^{\frac{1}{2}}_{D}(\Omega))}+C\|[(-\Delta)^{\frac{1}{2}},\chi]u\|_{L^{2}_{T}(H^{\frac{1}{2}}_{D}(\Omega))}+\|\chi u\|_{L^{2}_{T}(H^{\frac{1}{2}}_{D}(\Omega))}
		\end{align*}
		We denote these three contributions by $I+II+III$.
		
\textbf{Estimate of $III$}: Using the result for $s=0$ and the Sobolev embedding theorem, we have 
		\begin{align*}
			\|\chi u\|_{L^{2}_{T}(H^{\frac{1}{2}}_{D}(\Omega))}&\leq C_{T}\|u_{0}\|_{L^{2}(\Omega)}\\
			&\leq C_{T}\|u_{0}\|_{H^{1}_{D}(\Omega)}
		\end{align*}
\textbf{Estimate of $II$}:
Using Proposition \ref{Lemma2} for $s=\frac{1}{2}$ and the continuity of $ e^{tA_a}$ on $H^{\frac{1}{2}}_{D}(\Omega)$, we obtain				
\begin{align*}
			\|[(-\Delta)^{\frac{1}{2}},\chi]u\|_{L^{2}_{T}(H^{\frac{1}{2}}_{D}(\Omega))}&\leq C\|u\|_{L^{2}_{T}(H^{\frac{1}{2}}_{D}(\Omega))}\\
			&\leq CT^{\frac{1}{2}}\|u_{0}\|_{H^{\frac{1}{2}}_{D}(\Omega)}\\
			&\leq C_{T}\|u_{0}\|_{H^{1}_{D}(\Omega)}.
		\end{align*}
\textbf{Estimate of $I$}: Define $v:=(-\Delta)^{\frac{1}{2}}u$. Then $v$ solves	
		$$\left\{\begin{array}{lcr}
			i\partial_{t}v+\Delta v+i a(x)(-\Delta)^{\frac{1}{2}}a(x)v= -[(-\Delta)^{\frac{1}{2}},ia(-\Delta)^{\frac{1}{2}}a]u \;& \;\mathbb{R}\times\Omega,&\\
			v=0 &\mathbb{R}\times\partial\Omega &\\
			v(0,.)= (-\Delta)^{\frac{1}{2}}u_{0} \;&\; \Omega,&
		\end{array}\right.\\$$
By Duhamel's formula,
		\begin{equation*}
			v(t)=e^{tA_{a}}v(0)-i\int_{0}^{t}e^{(t-\tau)A_{a}}[(-\Delta)^{\frac{1}{2}},ia(-\Delta)^{\frac{1}{2}}a]ud\tau.
		\end{equation*}
	Expanding the commutator,
		\begin{align*}
			[(-\Delta)^{\frac{1}{2}},a(-\Delta)^{\frac{1}{2}}a]&=(-\Delta)^{\frac{1}{2}}a(-\Delta)^{\frac{1}{2}}a-a(-\Delta)^{\frac{1}{2}}a(-\Delta)^{\frac{1}{2}}\\			&=a(-\Delta)a+[(-\Delta)^{\frac{1}{2}},a](-\Delta)^{\frac{1}{2}}a-a(-\Delta)a-a(-\Delta)^{\frac{1}{2}}[a,(-\Delta)^{\frac{1}{2}}]\\
			&=[(-\Delta)^{\frac{1}{2}},a](-\Delta)^{\frac{1}{2}}a-a(-\Delta)^{\frac{1}{2}}[a,(-\Delta)^{\frac{1}{2}}],
		\end{align*}
we decompose $v=A+B+C$ accordingly.
		\begin{itemize}
\item For $A$,
		\begin{equation}
			\|\chi e^{tA_{a}}v(0)\|_{L^{2}_{T}(H^{\frac{1}{2}}_{D}(\Omega))}\leq C(T)\|v(0)\|_{L^{2}(\Omega)}\leq C(T)\|u_{0}\|_{H^{1}_{D}(\Omega)}.
		\end{equation}
\item For $B$, applying Minkowski's inequality, the result for the case $s=0$, Proposition \ref{Lemma2}, and the continuity of $e^{tA_a}$ on $H^{1}_{D}(\Omega)$, we get	
		\begin{align*}
			&\|\chi \int_{0}^{t}e^{(t-\tau)A_{a}}[(-\Delta)^{\frac{1}{2}},a](-\Delta)^{\frac{1}{2}}au(\tau)d\tau\|_{L^{2}_{T}(H^{\frac{1}{2}}_{D}(\Omega))}\\
			&=\| \int_{0}^{T}\chi 1_{\{0\leq \tau\leq t\}}e^{(t-\tau)A_{a}}[(-\Delta)^{\frac{1}{2}},a](-\Delta)^{\frac{1}{2}}au(\tau)d\tau\|_{L^{2}_{T}(H^{\frac{1}{2}}_{D}(\Omega))}\\
			&\leq C\| \int_{0}^{T}\|\chi 1_{\{0\leq \tau\leq t\}}e^{(t-s)A_{a}}[(-\Delta)^{\frac{1}{2}},a](-\Delta)^{\frac{1}{2}}au(\tau)\|_{H^{\frac{1}{2}}_{D}(\Omega)}d\tau\|_{L^{2}_{T}}\\
			&\leq C\int_{0}^{T}(\int_{0}^{T} 1_{\{0\leq \tau\leq t\}}\|\chi e^{(t-\tau)A_{a}}[(-\Delta)^{\frac{1}{2}},a](-\Delta)^{\frac{1}{2}}au(\tau)\|^{2}_{H^{\frac{1}{2}}_{D}(\Omega)}dt)^{\frac{1}{2}}d\tau\\
			&\leq C\int_{0}^{T}(\int_{\tau}^{T} \|\chi e^{(t-\tau)A_{a}}[(-\Delta)^{\frac{1}{2}},a](-\Delta)^{\frac{1}{2}}au(\tau)\|^{2}_{H^{\frac{1}{2}}_{D}(\Omega)}dt)^{\frac{1}{2}}d\tau\\
			&\leq C\int_{0}^{T}(\int_{0}^{T-\tau} \|\chi e^{tA_{a}}[(-\Delta)^{\frac{1}{2}},a](-\Delta)^{\frac{1}{2}}au(\tau)\|^{2}_{H^{\frac{1}{2}}_{D}(\Omega)}dt)^{\frac{1}{2}}d\tau\\
			&\leq C(T)\|[(-\Delta)^{\frac{1}{2}},a](-\Delta)^{\frac{1}{2}}au\|_{L^{1}_{T}(L^{2}(\Omega))}\\
			&\leq C(T)\|(-\Delta)^{\frac{1}{2}}au\|_{L^{1}_{T}(L^{2}(\Omega))}\\
			&\leq C(T)\|u\|_{L^{1}_{T}(H^{1}_{D}(\Omega))}\\
			&\leq C(T)\|u_{0}\|_{H^{1}_{D}(\Omega)}.
		\end{align*} 
	\item For $C$, similar arguments yield
		\begin{align*}
			\|\chi \int_{0}^{t}e^{(t-\tau)A_{a}}a(-\Delta)^{\frac{1}{2}}[a,(-\Delta)^{\frac{1}{2}}]u(\tau)d\tau\|_{L^{2}_{T}(H^{\frac{1}{2}}_{D}(\Omega))}&\leq C(T)\|a(-\Delta)^{\frac{1}{2}}[a,(-\Delta)^{\frac{1}{2}}]u\|_{L^{1}_{T}(L^{2}(\Omega))}\\
			&\leq C(T)\|[a,(-\Delta)^{\frac{1}{2}}]u\|_{L^{1}_{T}(H^{1}_{D}(\Omega))}\\
			&\leq C(T)\|u\|_{L^{1}_{T}(H^{1}_{D}(\Omega))}\\
			&\leq C(T)\|u_{0}\|_{H^{1}_{D}(\Omega)}.
		\end{align*} 
\end{itemize}
This proves Theorem \ref{theorem00} for $s=1$.
Moreover, since  $$\chi e^{\cdot A_{a}}:\, L^{2}(\Omega)\to L^{2}_{T}(H^{\frac{1}{2}}_{D}(\Omega)),$$
		and 
		$$\chi e^{\cdot A_{a}}:\, H^{1}_{D}(\Omega)\to L^{2}_{T}(H^{\frac{3}{2}}_{D}(\Omega)),$$
are continuous mappings,  interpolation via \eqref{H^s_D_interpolation} implies that 
		$$\chi e^{\cdot A_{a}}:\, H^{s}_{D}(\Omega)\to L^{2}_{T}(H^{s+\frac{1}{2}}_{D}(\Omega)),$$ 
		is continuous for every $s\in [0,1]$. This completes the proof of Theorem \ref{theorem00}.
\end{proof}
\begin{proof}[Proof of Theorem \ref{theorem3}]
By duality, estimate \eqref{eq2} is equivalent to showing that
\begin{equation}\label{eq1}
\| \int_{0}^{T} e^{-it\Delta} \chi f(t) \, dt \|_{H^{s}_{D}(\Omega)} \leq C \, \| f \|_{L^{2}([0,T]; H^{s-\frac{1}{2}}_{D}(\Omega))}
\end{equation}
holds for $s\in[0,1]$ and for all $f \in L^{2}([0,T]; H^{s-\frac{1}{2}}_{D}(\Omega))$.

We begin with the case $s=0$. Consider $v$ to be the solution of the following Schr\"odinger equation:
\[
\text{(LSE)}\quad
\begin{cases}
    i\partial_{t}v + \Delta v = 0 & \text{on } \mathbb{R} \times \Omega, \\
    v = 0 & \text{on } \mathbb{R} \times \partial\Omega, \\
    v(0, \cdot) = v_0 \in L^{2}(\Omega).
\end{cases}
\]
Since $\Omega$ is a non-trapping domain, the Kato-smoothing estimate yields:
\begin{equation}\label{KSE}
    \|\chi v\|_{L^{2}([0,T]; H^{\frac{1}{2}}_{D}(\Omega))} \leq C \|v_0\|_{L^{2}(\Omega)}.
\end{equation}
Now, we compute the duality pairing for $f \in L^{2}([0,T]; H^{-\frac{1}{2}}_{D}(\Omega))$:
\begin{align*}
    \left\langle \chi e^{i\cdot\Delta_{D}} v_{0}, f \right\rangle_{L^{2}_{t,x}}
    &= \int_{0}^{T} \int_{\Omega} \chi e^{it\Delta_{D}} v_{0} \, \bar{f} \, dx \, dt \\
    &= \int_{\Omega} \int_{0}^{T} v_{0} \, \overline{e^{-it\Delta_{D}} \chi f} \, dt \, dx \\
    &= \int_{\Omega} v_{0} \, \overline{\int_{0}^{T} e^{-it\Delta_{D}} \chi f \, dt} \, dx \\
    &= \left\langle v_{0}, \int_{0}^{T} e^{-it\Delta_{D}} \chi f \, dt \right\rangle_{L^{2}_{x}}.
\end{align*}
Consequently, applying the Kato-smoothing estimate \eqref{KSE} and H\"older's inequality, we find:
\begin{align*}
    \left| \left\langle v_{0}, \int_{0}^{T} e^{-it\Delta_{D}} \chi f \, dt \right\rangle_{L^{2}_{x}} \right|
    &= \left| \left\langle \chi e^{i\cdot\Delta_{D}} v_{0}, f \right\rangle_{L^{2}_{t,x}} \right| \\
    &\leq \|\chi e^{i\cdot\Delta_{D}} v_{0}\|_{L^{2}([0,T]; H^{\frac{1}{2}}_{D}(\Omega))} \, \|f\|_{L^{2}([0,T]; H^{-\frac{1}{2}}_{D}(\Omega))} \\
    &\leq C \|v_{0}\|_{L^{2}(\Omega)} \, \|f\|_{L^{2}([0,T]; H^{-\frac{1}{2}}_{D}(\Omega))}.
\end{align*}
Taking the supremum over all $v_0 \in L^2(\Omega)$ with $\|v_0\|_{L^2(\Omega)} \leq 1$ yields the desired estimate for $s=0$:
\begin{equation}\label{ineff}
    \left\| \int_{0}^{T} e^{-it\Delta_{D}} \chi f \, dt \right\|_{L^{2}(\Omega)} \leq C \|f\|_{L^{2}([0,T]; H^{-\frac{1}{2}}_{D}(\Omega))}.
\end{equation}

\noindent\textbf{Case $s=1$}.
We have
\begin{align*}
    \left\| \int_{0}^{T} e^{-it\Delta_{D}} \chi f \, dt \right\|_{H^{1}_{D}(\Omega)} 
    & \lesssim   \left\| (-\Delta_{D})^{\frac{1}{2}} \int_{0}^{T} e^{-it\Delta_{D}} \chi f \, dt \right\|_{L^{2}(\Omega)}+\left\| \int_{0}^{T} e^{-it\Delta_{D}} \chi f \, dt \right\|_{L^{2}(\Omega)}.
    \end{align*}
    The second term is estimated from the case $s=0$. The first term is treated as follows
    \begin{align*}
     \left\| (-\Delta_{D})^{\frac{1}{2}} \int_{0}^{T} e^{-it\Delta_{D}} \chi f \, dt \right\|_{L^{2}(\Omega)}&\lesssim \left\| \int_{0}^{T} e^{-it\Delta_{D}} (-\Delta_{D})^{\frac{1}{2}} \chi f \, dt \right\|_{L^{2}(\Omega)}  \\
    &\lesssim \left\| \int_{0}^{T} e^{-it\Delta_{D}} [ (-\Delta_{D})^{\frac{1}{2}}, \chi ] f \, dt \right\|_{L^{2}(\Omega)} + \left\| \int_{0}^{T} e^{-it\Delta_{D}} \chi (-\Delta_{D})^{\frac{1}{2}} f \, dt \right\|_{L^{2}(\Omega)}.
\end{align*}
We now estimate these two terms separately. For the first term, we use the unitarity of $e^{-it\Delta_{D}}$ on $L^{2}(\Omega)$, Minkowski's integral inequality and Proposition \ref{Lemma2}
\begin{align*}
    \left\| \int_{0}^{T} e^{-it\Delta_{D}} [ (-\Delta_{D})^{\frac{1}{2}}, \chi ] f \, dt \right\|_{L^{2}(\Omega)}
    &\lesssim \int_{0}^{T} \| e^{-it\Delta_{D}} [ (-\Delta_{D})^{\frac{1}{2}}, \chi ] f(t) \|_{L^{2}(\Omega)} \, dt \\
    &\lesssim \int_{0}^{T} \| [ (-\Delta_{D})^{\frac{1}{2}}, \chi ] f(t) \|_{L^{2}(\Omega)} \, dt.\\
    &\lesssim T^{\frac{1}{2}} \left( \int_{0}^{T} \| [ (-\Delta_{D})^{\frac{1}{2}}, \chi ] f(t) \|_{L^{2}(\Omega)}^{2} \, dt \right)^{\frac{1}{2}} \\
    &\lesssim  T^{\frac{1}{2}} \| f \|_{L^{2}([0,T]; L^{2}(\Omega))} \\
    &\lesssim T^{\frac{1}{2}} \| f \|_{L^{2}([0,T]; H^{\frac{1}{2}}_{D}(\Omega))}.
\end{align*}
For the second term, we apply the result for $s=0$ with the function $(-\Delta)^{\frac{1}{2}}f$, we obtain
\begin{align*}
    \left\| \int_{0}^{T} e^{-it\Delta_{D}} \chi (-\Delta_{D})^{\frac{1}{2}} f \, dt \right\|_{L^{2}(\Omega)}
    &\lesssim \| (-\Delta_{D})^{\frac{1}{2}} f \|_{L^{2}([0,T]; H^{-\frac{1}{2}}_{D}(\Omega))}
\end{align*}    
By duality, the boundedness of the operator 
\[
(-\Delta_{D})^{\frac{1}{2}} : H^1_D(\Omega) \to L^2(\Omega)
\] 
implies that its extension 
\[
(-\Delta_{D})^{\frac{1}{2}} : L^2(\Omega) \to H^{-1}_D(\Omega)
\] 
is likewise bounded. Interpolating between these two spaces using \eqref{H^s_D_interpolation} establishes that the operator
\[
(-\Delta_{D})^{\frac{1}{2}} : H^{\frac{1}{2}}_D(\Omega) \to H^{-\frac{1}{2}}_D(\Omega)
\]
is bounded.
Consequently, we deduce the following estimate:
\[  
\left\| \int_{0}^{T} e^{-it\Delta_{D}} \chi (-\Delta_{D})^{\frac{1}{2}} f \, dt \right\|_{L^{2}(\Omega)} \lesssim \| f \|_{L^{2}([0,T]; H^{\frac{1}{2}}_{D}(\Omega))}.
\]
Combining the estimates for both terms, we obtain:
\[
\left\| \int_{0}^{T} e^{-it\Delta_{D}} \chi f \, dt \right\|_{H^{1}_{D}(\Omega)} \lesssim \max(1, T^{\frac{1}{2}}) \| f \|_{L^{2}([0,T]; H^{\frac{1}{2}}_{D}(\Omega))}.
\]
This completes the proof for $s=1$.

The result for $s\in(0,1)$ is obtained by interpolation.
Which ends the proof of the theorem.
\end{proof}
\section{Strichartz estimates}
  This section is devoted to proving the Strichartz estimates, leveraging the Kato-smoothing estimate established in the previous section.


\begin{proof}[Proof of Theorem \ref{theorem0}]

By a standard density argument, it suffices to establish the Strichartz estimates for smooth initial data $u_0 \in C_c^\infty(\Omega)$. Therefore, throughout the rest of this section, we assume $u_0 \in C_c^\infty(\Omega)$, which guarantees that $u\in C([0,\infty), H^2(\Omega) \cap H^1_0(\Omega))$.

Let $(p,q)$ be a strictly admissible pair and  $u$ be a solution to the following linear regularized Schr\"odinger equation: 
$$(LRSE)\left\{\begin{array}{lcr}
 		i\partial_{t}u+\Delta_{D} u+ia(x)(-\Delta_{D})^{\frac{1}{2}}a(x)u=0 \;& \;\mathbb{R}\times\Omega,&\\
	    		u=0 &\mathbb{R}\times\partial\Omega &\\
	    		u(0,.)=u_{0} \;&\; \Omega,&	 \end{array}\right.\\$$
Let $\varepsilon$ be the minimum distance between any two disjoint compact sets $(\mathcal{K}_i)_{1\leq i\leq N}$:
	    	\[
	    	\varepsilon = \min \{ d(\mathcal{K}_{i}, \mathcal{K}_{j}) : i \neq j \}.
	    	\]
	    	For each $j = 1, \dots, N-1$, define the neighbourhood
	    	\[
	    	J_{j,\varepsilon} = \{ x \in \mathbb{R}^{d} : d(x, \mathcal{K}_{j}) < \varepsilon/8 \}\cap \overline{\Omega}.
	    	\]
	    	Now we will construct a partition of unity as follow:
	    	Choose $(\chi_{j})_{j=1}^{N} \subset C^{\infty}(\overline{\Omega})$ such that:
	    	\begin{itemize}
	    		\item $\chi_{j} \equiv 1$ on $J_{j,\varepsilon}$ for $j = 1, \dots, N-1$,
	    		\item $\operatorname{supp}(\chi_{j}) \subset J_{j,2\varepsilon}$ for $j = 1, \dots, N-1$,
	    		\item $\chi_{N} = 1 - \displaystyle\sum_{j=1}^{N-1} \chi_{j}$.
	    	\end{itemize}
	    	By construction, $\operatorname{supp}(\chi_{i}) \cap \operatorname{supp}(\chi_{j}) = \emptyset$ for all $i \neq j$, $i,j\in \{1,..., N-1\}$ and 
	    	$$1=\sum_{j=1}^{N}\chi_{j}(x).$$	    	
	    	For $j = 1, \dots, N$, let $\Delta_{D,j}$ denote the Laplacian on $\Omega_{j} = \mathbb{R}^{d} \setminus \mathcal{K}_{j}$ with domain $H^{1}_{0}(\Omega_{j}) \cap H^{2}(\Omega_{j})$. We decompose the solution as:
	    	\[
	    	u(t) = \sum_{j=1}^{N} \chi_{j} u(t) = \sum_{j=1}^{N} w_{j}(t).
	    	\]
Since $u\in C([0,\infty); H^2(\Omega) \cap H^1_0(\Omega))$, then by extending $w_j(t, \cdot)$ by zero inside the obstacles $(\mathcal{K}_i)_{i \neq j}$, $w_j$ can be naturally identified as an element of $C([0,\infty); H^2(\Omega) \cap H^1_0(\Omega))$. Since $\operatorname{supp}(\chi_j) \cap \mathcal{K}_i = \emptyset$ for all $i \neq j$, the extended function $w_j = \chi_j u$ satisfies $w_j(t) \in H^2(\Omega_j) \cap H^1_0(\Omega_j)$ for all $t\geq 0$, yielding the strong identity:$$ \Delta_{D,j}(\chi_j u) = \Delta_D(\chi_j u) \quad \text{in } L^2(\Omega_j). $$
    This shows that $w_j$ satisfies the inhomogeneous Schr\"odinger equation:
	    	\[
	    	\text{(LSE}_j\text{)}\quad
	    	\begin{cases}
	    		i\partial_{t}w_{j} + \Delta_{D,j} w_{j} =  -i\chi_{j} a(x)(-\Delta_{D})^{\frac{1}{2}}a(x)u + [\Delta_{D}, \chi_{j}]u& \text{on } \mathbb{R} \times \Omega_{j}, \\
	    		w_{j} = 0 & \text{on } \mathbb{R} \times \partial\Omega_{j}, \\
	    		w_{j}(0, \cdot) = \chi_{j} u_{0} & \text{on } \Omega_{j}.
	    	\end{cases}
	    	\]
By Duhamel's formula, we have:
	    	\begin{align*}
	    		w_{j}(t) &= e^{it\Delta_{D,j}}(\chi_{j} u_{0}) + i\int_{0}^{t} e^{i(t-\tau)\Delta_{D,j}}[\Delta_{D}, \chi_{j}]u(\tau) \, d\tau \\
	    		&\quad - \int_{0}^{t} e^{i(t-\tau)\Delta_{D,j}}\chi_{j}a(-\Delta_{D})^{\frac{1}{2}}a u(\tau) \, d\tau.	\\&:= w_{j,1}(t) + w_{j,2}(t) + w_{j,3}(t).   	\end{align*}
	\noindent\textbf{Estimate for $w_{j,1}$:}
	    	By Theorem 1.7 of \cite{IO2010}, we obtain:
	    	\begin{align}
	    		\|w_{j,1}\|_{L^{p}_{T}(L^{q}(\Omega_{j}))} &\leq C \|\chi_{j}u_{0}\|_{L^{2}(\Omega_{j})}\nonumber\\
	    		&= C\|\chi u_{0}\|_{L^{2}(\Omega_{j})}\nonumber\\
	    		&\leq C\|u_{0}\|_{L^{2}(\Omega)}\nonumber \label{1.3}.
	    	\end{align}
	    	\noindent\textbf{Estimate for $w_{j,2}$ and $w_{j,3}$:}
	    	Consider the general form:
	    	\[
	    	\mathcal{I}[f](t) = \int_{0}^{T} e^{i(t-\tau)\Delta_{D,j}} \chi f(\tau) \, d\tau.
	    	\]
	    	Using Theorem 1.7 of \cite{IO2010} and Lemma \ref{Lemma}, we estimate:
	    	\begin{align*}
	    		\|\mathcal{I}[f]\|_{L^{p}_{T}(L^{q}(\Omega_{j}))}
	    		&= \left\| e^{i\cdot\Delta_{j}} \int_{0}^{T} e^{-i\tau\Delta_{j}} \chi f(\tau) \, d\tau \right\|_{L^{p}_{T}(L^{q}(\Omega_{j}))} \\
	    		&\leq C \left\| \int_{0}^{T} e^{-i\tau\Delta_{D,j}} \chi f(\tau) \, d\tau \right\|_{L^{2}(\Omega_{j})} \\
	    		&\leq C \|f\|_{L^{2}([0,T]; H^{-\frac{1}{2}}_{D,j}(\Omega_{j}))}.
	    	\end{align*}
	    	
	    	Now, apply this to the specific source terms.
	    	
	    	\begin{itemize}
	    		\item For $f = [\Delta_{D}, \chi_{j}]u$: Choose $\tilde{\chi}_{j} \in C^{\infty}_{0}(\mathbb{R}^{d})$ with $\operatorname{supp}(\tilde{\chi}_{j}) \subset J_{j,3\varepsilon}\subset \Omega\cap\Omega_{j}$ and $\tilde{\chi}_{j} \equiv 1$ on $\operatorname{supp}(\chi_{j})$. Then:
	    		\begin{align*}
	    			\|[\Delta_{D}, \chi_{j}]u\|_{L^{2}([0,T]; H^{-\frac{1}{2}}_{D,j}(\Omega_{j}))}
	    			&= \|\tilde{\chi}_{j}[\Delta_{D}, \chi_{j}](\tilde{\chi}_{j} u)\|_{L^{2}([0,T]; H^{-\frac{1}{2}}_{D,j}(\Omega_{j}))} \\
	    			&\leq \|[\Delta_{D}, \chi_{j}](\tilde{\chi}_{j} u)\|_{L^{2}([0,T]; H^{-\frac{1}{2}}_{D}(\Omega))} \\
	    			&\leq C \|\tilde{\chi}_{j} u\|_{L^{2}([0,T]; H^{\frac{1}{2}}_{D}(\Omega))} \\
	    			&\leq C \|\tilde{\chi}_{j} u\|_{L^{2}([0,T]; H^{\frac{1}{2}}_{D}(\Omega))} \\
	    			&\leq C(T) \|u_{0}\|_{L^{2}(\Omega)},
	    		\end{align*}
	    		where the last inequality follows from the Kato-smoothing effect.
	    		\item For $f = \chi_{j}a(-\Delta_{D})^{\frac{1}{2}}a u$: Since $\operatorname{supp}(\chi_{j})\subset \Omega\cap \Omega_{j}$, a similar argument yields:
	    		\[
	    		\|\chi_{j}a(-\Delta_{D})^{\frac{1}{2}}a u\|_{L^{2}([0,T]; H^{-\frac{1}{2}}_{D}(\Omega_{j}))} \leq C(T) \|u_{0}\|_{L^{2}(\Omega)}.
	    		\]
	    	\end{itemize}
	    	Therefore, we obtain the bound for the full integrals:
	    	\[
	    	\left\| \int_{0}^{T} e^{i(\cdot-\tau)\Delta_{j}} f(\tau) \, d\tau \right\|_{L^{p}_{T}(L^{q}(\Omega_{j}))} \leq C(T) \|u_{0}\|_{L^{2}(\Omega)}.
	    	\]
	    	By the Christ-Kiselev lemma (since $p > 2$ for a strictly admissible pair), we conclude:
	    	\begin{align*}
	    		\|w_{j,2}\|_{L^{p}_{T}(L^{q}(\Omega_{j}))} &\leq C(T) \|u_{0}\|_{L^{2}(\Omega)}, \\
	    		\|w_{j,3}\|_{L^{p}_{T}(L^{q}(\Omega_{j}))} &\leq C(T) \|u_{0}\|_{L^{2}(\Omega)}.
	    	\end{align*}
	    	Combining all estimates:
	    	\begin{align*}
	    		\|u\|_{L^{p}_{T}(L^{q}(\Omega))}
	    		&\leq \sum_{j=1}^{N} \|\chi_{j} u\|_{L^{p}_{T}(L^{q}(\Omega))} \\
	    		&\leq C \sum_{j=1}^{N} \|w_{j}\|_{L^{p}_{T}(L^{q}(\Omega_{j}))}  \\
	    		&\leq C \sum_{j=1}^{N} \left( \|w_{j,1}\|_{L^{p}_{T}(L^{q}(\Omega_{j}))} + \|w_{j,2}\|_{L^{p}_{T}(L^{q}(\Omega_{j}))} + \|w_{j,3}\|_{L^{p}_{T}(L^{q}(\Omega_{j}))} \right) \\
	    		&\leq C(N, T) \|u_{0}\|_{L^{2}(\Omega)}.
	    	\end{align*}
	    		Now we turn to prove \eqref{1.2}. Since, the operator $A_{a}:=-i\Delta-a(x)(-\Delta_{D})^{\frac{1}{2}}a(x)$ is not self-adjoint. Then the $TT^{\star}$ argument fails, we argue as follows
	    	\begin{alignat*}{3}
	    		\|\int_{0}^{t}e^{(t-s)A_{a}}f(s)ds\|_{L^{p}_{T}(L^{q}(\Omega))}&\leq \|\int_{0}^{T} 1_{\{0\leq s\leq t\}}e^{(t-s)A_{a}}f(s)ds\|_{L^{p}_{T}(L^{q}(\Omega))}\\
	    		&\leq \int_{0}^{T}(\int_{s}^{T}\|e^{(t-s) A_{a}}f(s)\|_{L^{q}(\Omega)}^{p} dt)^{\frac{1}{p}}ds\\
	    		&\leq \int_{0}^{T}(\int_{0}^{T-s}\|e^{i\tau A_{a}}f(s)\|_{L^{q}(\Omega)}^{p} d\tau)^{\frac{1}{p}}ds\\
	    		&\leq \int_{0}^{T}(\int_{0}^{T}\|e^{\tau A_{a}}f(s)\|_{L^{q}(\Omega)}^{p} d\tau)^{\frac{1}{p}}ds\\
	    		&\leq \int_{0}^{T}\|f(s)\|_{L^{2}(\Omega)}ds=\|f\|_{L^{1}_{T}(L^{2}(\Omega))}.
	    	\end{alignat*} 
	    	This proves \eqref{1.2}.  
	    	Arguing as in the previous proof, we have 
	    	\[\|\int_{t}^{T}e^{(t-s)A_{a}^{\star}}f(s)ds\|_{L^{p}_{T}(L^{q}(\Omega))}\leq C(T)\|f\|_{L^{1}_{T}(L^{2}(\Omega))}.\]
	    	By duality, we have
	    	\[\|\int_{0}^{t}e^{(t-s)A_{a}}f(s)ds\|_{L^{\infty}_{T}(L^{2}(\Omega))}\leq C(T)\|f\|_{L^{p'}_{T}(L^{q'}(\Omega))}.\]
	    	This completes the proof of Theorem \ref{theorem0}.

\end{proof}	
\begin{proof}[Proof of Corollary \ref{cor}]
     Let us prove \eqref{C1}. Using \cite[Theorem 1.4]{JL2024}, for $2<q<d$ we have
     \begin{align*}
         \|u\|_{L^{p}_{T}(W^{1,q}(\Omega))}&\lesssim \|u\|_{L^{p}_{T}(L^{q}(\Omega))}+\|\nabla u\|_{L^{p}_{T}(L^{q}(\Omega))}\\
         &\lesssim \|u\|_{L^{p}_{T}(L^{q}(\Omega))}+\|(-\Delta_{D})^{\frac{1}{2}} u\|_{L^{p}_{T}(L^{q}(\Omega))}.
     \end{align*}
     The first term is estimated using Theorem \ref{theorem0}. For the second term we define $w:=(-\Delta_{D})^{\frac{1}{2}}u$. Then $w$ solves	
	    	 \[\left\{\begin{array}{lcr}
	    	 	i\partial_{t}w+\Delta w+i a(x)(-\Delta_{D})^{\frac{1}{2}}a(x)w= -[(-\Delta_{D})^{\frac{1}{2}},ia(-\Delta_{D})^{\frac{1}{2}}a]u \;& \;\mathbb{R}\times\Omega,&\\
	    	 	w=0 &\mathbb{R}\times\partial\Omega &\\
	    	 	w(0,.)= (-\Delta_{D})^{\frac{1}{2}}u_{0}:=w_0 \;&\; \Omega.&
	    	 \end{array}\right.\]
	    	 By Duhamel's formula,
	    	 \begin{equation*}
	    	 	w=e^{tA_{a}}w_{0}-i\int_{0}^{t}e^{(t-\tau)A_{a}}[(-\Delta_{D})^{\frac{1}{2}},ia(-\Delta_{D})^{\frac{1}{2}}a]ud\tau.
	    	 \end{equation*}
Expanding the commutator,
\begin{equation*}
	[(-\Delta_{D})^{\frac{1}{2}},a(-\Delta_{D})^{\frac{1}{2}}a]=[(-\Delta_{D})^{\frac{1}{2}},a](-\Delta_{D})^{\frac{1}{2}}a-a(-\Delta_{D})^{\frac{1}{2}}[a,(-\Delta_{D})^{\frac{1}{2}}].
\end{equation*}
By Theorem \ref{theorem0}, we have
\begin{align*}
	\|e^{tA_{a}}w_{0}\|_{L^{p}_T (L^{q}(\Omega))}&\leq C(T)\|w_{0}\|_{L^{2}(\Omega)}\\
	&\leq C(T)\|u_{0}\|_{H^{1}_{D}(\Omega)}. 
\end{align*}
For the non-homogeneous term using Minkowski integral inequality and Theorem \ref{theorem0}, we have
\begin{align*}
&\| \int_{0}^{t}e^{(t-\tau)A_{a}}[(-\Delta_{D})^{\frac{1}{2}},a](-\Delta_{D})^{\frac{1}{2}}au(\tau)d\tau\|_{L^{p}_{T}(L^{q}(\Omega))}\\
&=\| \int_{0}^{T} 1_{\{0\leq \tau\leq t\}}e^{(t-\tau)A_{a}}[(-\Delta_{D})^{\frac{1}{2}},a](-\Delta_{D})^{\frac{1}{2}}au(\tau)d\tau\|_{L^{p}_{T}(L^{q}_{D}(\Omega))}\\
&\leq C\| \int_{0}^{T}\| 1_{\{0\leq \tau\leq t\}}e^{(t-s)A_{a}}[(-\Delta_{D})^{\frac{1}{2}},a](-\Delta_{D})^{\frac{1}{2}}au(\tau)\|_{L^{q}(\Omega)}d\tau\|_{L^{p}_{T}}\\
&\leq C\int_{0}^{T}(\int_{0}^{T} 1_{\{0\leq \tau\leq t\}}\|e^{(t-\tau)A_{a}}[(-\Delta_{D})^{\frac{1}{2}},a](-\Delta_{D})^{\frac{1}{2}}au(\tau)\|^{p}_{L^{q}(\Omega)}dt)^{\frac{1}{p}}d\tau\\
&\leq C\int_{0}^{T}(\int_{\tau}^{T} \| e^{(t-\tau)A_{a}}[(-\Delta_{D})^{\frac{1}{2}},a](-\Delta_{D})^{\frac{1}{2}}au(\tau)\|^{p}_{L^{q}(\Omega)}dt)^{\frac{1}{p}}d\tau\\
&\leq C\int_{0}^{T}(\int_{0}^{T-\tau} \| e^{tA_{a}}[(-\Delta_{D})^{\frac{1}{2}},a](-\Delta_{D})^{\frac{1}{2}}au(\tau)\|^{p}_{L^{q}(\Omega)}dt)^{\frac{1}{p}}d\tau\\
&\leq C(T)\|[(-\Delta_{D})^{\frac{1}{2}},a](-\Delta_{D})^{\frac{1}{2}}au\|_{L^{1}_{T}(L^{2}(\Omega))}.
\end{align*}
By Proposition \ref{Lemma2} and Theorem \ref{theorem00} we obtain 
\begin{align*}
\|[(-\Delta_{D})^{\frac{1}{2}},a](-\Delta_{D})^{\frac{1}{2}}au\|_{L^{1}_{T}(L^{2}(\Omega))}&\leq C(T)\|(-\Delta_{D})^{\frac{1}{2}}au\|_{L^{1}_{T}(L^{2}(\Omega))}\\
&\leq C(T)\|au\|_{L^{2}_{T}(H^{1}_{D}(\Omega))}\\
&\leq C(T)\|u_{0}\|_{H^{\frac{1}{2}}_{D}(\Omega)}\\
&\leq C(T)\|u_{0}\|_{H^{1}_{D}(\Omega)}.
\end{align*}
	    	Arguing as above, we obtain  
	    	 	\begin{align*}
	    	 	\| \int_{0}^{t}e^{(t-\tau)A_{a}}a(-\Delta_{D})^{\frac{1}{2}}[a,(-\Delta_{D})^{\frac{1}{2}}]u(\tau)d\tau\|_{L^{p}_{T}(L^{q}(\Omega))}
	    	 	&\leq C(T)\|a(-\Delta_{D})^{\frac{1}{2}}[a,(-\Delta_{D})^{\frac{1}{2}}]u\|_{L^{1}_{T}(L^{2}(\Omega))}.
                \end{align*}
Using Proposition \ref{Lemma2} and the continuity of $e^{tA_{a}}$ from $H^{1}_{D}(\Omega)$ to itself we obtain
                \begin{align*}
	    	 	 \|a(-\Delta_{D})^{\frac{1}{2}}[a,(-\Delta_{D})^{\frac{1}{2}}]u\|_{L^{1}_{T}(L^{2}(\Omega))}
	    	 	&\leq C(T)\|u_{0}\|_{H^{1}_{D}(\Omega)}.
	    	 \end{align*}
	    	We conclude that
	    	\begin{equation*}
	    		\|w\|_{L^{p}_{T}(L^{q}(\Omega))}\leq C(T)\|u_0\|_{H^{1}_{D}(\Omega)}.
	    	\end{equation*}
            This completes the proof of \eqref{C1}
            
            Now we turn to prove \eqref{C2}. Since, the operator $A_{a}:=-i\Delta-a(x)(-\Delta_{D})^{\frac{1}{2}}a(x)$ is not self-adjoint then the $TT^{\star}$ argument fails. We argue as follows
	    	\begin{alignat*}{3}
	    		\|\int_{0}^{t}e^{(t-s)A_{a}}f(s)ds\|_{L^{p}_{T}(W^{1,q}(\Omega))}&\leq \|\int_{0}^{T} 1_{\{0\leq s\leq t\}}e^{(t-s)A_{a}}f(s)ds\|_{L^{p}_{T}(W^{1,q}(\Omega))}\\
	    		&\leq \int_{0}^{T}(\int_{s}^{T}\|e^{(t-s) A_{a}}f(s)\|_{W^{1,q}(\Omega)}^{p} dt)^{\frac{1}{p}}ds\\
	    		&\leq \int_{0}^{T}(\int_{0}^{T-s}\|e^{i\tau A_{a}}f(s)\|_{W^{1,q}(\Omega)}^{p} d\tau)^{\frac{1}{p}}ds\\
	    		&\leq \int_{0}^{T}(\int_{0}^{T}\|e^{\tau A_{a}}f(s)\|_{W^{1,q}(\Omega)}^{p} d\tau)^{\frac{1}{p}}ds\\
	    		&\leq \int_{0}^{T}\|f(s)\|_{H^{1}_{D}(\Omega)}ds=\|f\|_{L^{1}_{T}(H^{1}_{D}(\Omega))}.
	    	\end{alignat*} 
	    	  
\end{proof}
\section{$H^{1}$- Local well-posedness}
In this section, we establish the well-posedness of the nonlinear regularized Schr\"odinger equation with initial data in $ H^{1}_{D}(\Omega)$.

\begin{proof}[Proof of theorem \ref{th2}]
\textbf{First case: $d\geq 3$ and $0<\alpha <\min (\dfrac{4}{d-2},\dfrac{2}{(d-4)_+})$}.

Fix constants $R, T > 0$. Let $u_0 \in H^1_D$, let $q$ satisfy condition \eqref{eq1}, and let $p$ be such that the pair $(p, q)$ is admissible. We define the complete metric space
	$$E(T)=\{u\in L^{p}_{T}(W^{1,q}(\Omega))\cap L^{\infty}_{T}(H^{1}_{D}(\Omega));\;\|u\|_{E(T)}=\|u\|_{L^{p}_{T}(W^{1,q}(\Omega))}+\|u\|_{L^{\infty}_{T}(H^{1}_{D}(\Omega))}\leq R\}.$$
Our objective is to prove that for a suitable choice of $R$ and $T$, the map $\Phi: E(T) \to E(T)$ defined by	
	\begin{align*}
\Phi(u)(t) := e^{tA_a}u_0 + i\int_0^t e^{(t-s)A_a}(\lambda |u|^\alpha u)(s) , ds
\end{align*}
is a contraction.

Applying the definition of the $E(T)-$norm together with Corollary \ref{cor}, we obtain
	\begin{alignat*}{3}
		\|\Phi(u)\|_{E(T)}&\leq \|e^{tA_{a}}u_{0}\|_{E(T)}+\|\int_{0}^{t}e^{(t-s)A_{a}}(\lambda |u|^{\alpha}u)(s)ds\|_{E(T)}\\
		&\leq C\big(\|u_{0}\|_{H^{1}_{D}(\Omega)}+\| |u|^{\alpha}u\|_{L^{1}_{T}(H^{1}_{D}(\Omega))}\big).
	\end{alignat*}	
	We next estimate the nonlinear term:
	$$\||u|^{\alpha}u\|_{L^{1}_{T}(H^{1}_{D}(\Omega))}\leq C(\| |u|^{\alpha}u\|_{L^{1}_{T}(L^{2}(\Omega))}+\|\nabla (|u|^{\alpha}u)\|_{L^{1}_{T}(L^{2}(\Omega))}).$$ 
	For the first component,
		\begin{alignat*}{3}
		\| |u|^{\alpha}u\|_{L^{1}_{T}(L^{2}(\Omega))}&\lesssim\||u|^{\alpha+1}\|_{L^{1}_{T}(L^{2}(\Omega))}\\
		&\lesssim\|u\|_{L^{\alpha+1}_{T}(L^{2(\alpha+1)}(\Omega))}^{\alpha+1}\\
		&\lesssim T^{1-\frac{\alpha+1}{p}}\|u\|_{L^{p}_{T}(W^{1,q}(\Omega))}^{\alpha+1}\\
		&\lesssim T^{1-\frac{\alpha+1}{p}}\|u\|_{E(T)}^{\alpha+1},
	\end{alignat*}
	where we used that $q<d$, $\alpha+1< p$ and  $q\leq 2(\alpha+1)\leq \frac{dq}{d-q}.$
Since $(p,q)$ is admissible, this condition is equivalent to	
	$$\frac{1}{2}-\frac{2}{d(\alpha+1)}\leq \frac{1}{q},\; \text{ and }\frac{1}{2(\alpha+1)}\leq \frac{1}{q}\leq \frac{1}{2(\alpha+1)}+\frac{1}{d}.$$
	which is satisfied as soon as $q$ fulfills \eqref{eq1}.
	
For the gradient term, we have
	\begin{alignat*}{3}
		\|\nabla(|u|^{\alpha}u)\|_{L^{1}_{T}(L^{2}(\Omega))}&\lesssim \||\nabla u||u|^{\alpha}\|_{L^{1}_{T}(L^{2}(\Omega))}\\
		&\lesssim \|\|\nabla u\|_{L^{q}(\Omega)}\||u|^{\alpha}\|_{L^{\tilde{q}}(\Omega)}\|_{L^{1}_{T}}\\
		&\lesssim \|\nabla u\|_{L^{p}_{T}(L^{q}(\Omega))}\|u\|_{L^{\alpha p'}_{T}(L^{\alpha \tilde{q}}(\Omega))}\\
		&\lesssim T^{\frac{1}{p'}-\frac{\alpha}{p}}\|\nabla u\|_{L^{p}_{T}(L^{q}(\Omega))}\|u\|_{L^{p}_{T}(W^{1,q}(\Omega))}^{\alpha}\\
        &\lesssim T^{\frac{1}{p'}-\frac{\alpha}{p}}\| u\|_{L^{p}_{T}(W^{1,q}(\Omega))}\|u\|_{L^{p}_{T}(W^{1,q}(\Omega))}^{\alpha}\\
		&\lesssim T^{1-\frac{\alpha+1}{p}}\|u\|_{E(T)}^{\alpha+1},
	\end{alignat*}
	where
	$$\frac{1}{2}=\frac{1}{q}+\frac{1}{\tilde{q}} \; \text{ and } \; q\leq \alpha\tilde{q}\leq \frac{dq}{d-q}.$$ 
	This is equivalent to,
	$$\frac{1}{2(\alpha+1)}\leq \frac{1}{q}\leq \frac{1}{2(\alpha+1)}+\frac{\alpha}{d(\alpha+1)},$$
which again holds since $q$ satisfies \eqref{eq1}. 
	Consequently, 
	$$\||u|^{\alpha}u\|_{L^{1}_{T}(H^{1}_{D}(\Omega))}\leq 2T^{1-\frac{\alpha+1}{p}}\|u\|_{E(T)}^{\alpha+1}.$$
	We now establish the estimate
	\begin{equation}\label{prop2}
		\||u|^{\alpha}u-|v|^{\alpha}v\|_{L^{1}_{T}(H^{1}_{D}(\Omega))}\leq \|u-v\|_{E_{T}}T^{1-\frac{\alpha}{p}}(\|u\|_{E_(T)}^{\alpha}+\|v\|_{E(T)}^{\alpha}),
	\end{equation}
	Using the inequality
	$$||u|^{\alpha}u-|v|^{\alpha}v|\lesssim |u-v|(|u|^{\alpha}+|v|^{\alpha}),$$
	we decompose
	\begin{alignat*}{3}
		\||u|^{\alpha}u-|v|^{\alpha}v\|_{L^{1}_{T}(H^{1}_{D}(\Omega))}&\lesssim\||u-v|(|u|^{\alpha}+|v|^{\alpha})\|_{L^{1}_{T}(L^{2}(\Omega))}+\|\nabla(|u-v|(|u|^{\alpha}+|v|^{\alpha}))\|_{L^{1}_{T}(L^{2}(\Omega))}\\
		&=I+II.
	\end{alignat*}	
	\begin{itemize}
		\item  For $I$,
		\begin{alignat*}{3}
			I&\lesssim\||u-v||u|^{\alpha}\|_{L^{1}_{T}(L^{2}(\Omega))}+\||u-v||v|^{\alpha}\|_{L^{1}_{T}(L^{2}(\Omega))}\\
			&\lesssim \|u-v\|_{L^{p}_{T}(L^{q}(\Omega))}\|u\|_{L^{\alpha p'}_{T}(L^{\alpha\tilde{q}}(\Omega))}^{\alpha}+\|u-v\|_{L^{p}_{T}(L^{q}(\Omega))}\|v\|_{L^{\alpha p'}_{T}(L^{\alpha\tilde{q}}(\Omega))}^{\alpha}\\
			&\lesssim T^{(\frac{1}{\alpha p'}-\frac{1}{p})\alpha}\|u-v\|_{E(T)}(\|u\|_{L^{p}_{T}(W^{1,q}(\Omega))}^{\alpha}+\|v\|_{L^{p}_{T}(W^{1,q}(\Omega))}^{\alpha})\\
			&\lesssim T^{(\frac{1}{\alpha p'}-\frac{1}{p})\alpha}\|u-v\|_{E(T)}(\|u\|_{E(T)}^{\alpha}+\|v\|_{E(T)}^{\alpha})\\
			&\lesssim T^{1-\frac{\alpha+1}{p}}(\|u\|_{E(T)}^{\alpha}+\|v\|_{E(T)}^{\alpha})\|u-v\|_{E(T)}.
		\end{alignat*} 
		\item For $II$,
		\begin{alignat*}{3}
			II&\lesssim\||\nabla(u-v)||u|^{\alpha}\|_{L^{1}_{T}(L^{2}(\Omega))}+\||\nabla(u-v)||v|^{\alpha}\|_{L^{1}_{T}(L^{2}(\Omega))}\\
			&\lesssim\|\nabla(u-v)\|_{L^{p}_{T}(L^{q}(\Omega))}\|u\|_{L^{\alpha p'}_{T}(L^{\alpha\tilde{q}}(\Omega))}^{\alpha}+\|\nabla(u-v)\|_{L^{p}_{T}(L^{q}(\Omega))}\|v\|_{L^{\alpha p'}_{T}(L^{\alpha\tilde{q}}(\Omega))}^{\alpha}\\
			&\lesssim T^{(\frac{1}{\alpha p'}-\frac{1}{p})\alpha}\|u-v\|_{E(T)}(\|u\|_{L^{p}_{T}(W^{1,q}(\Omega))}^{\alpha}+\|v\|_{L^{p}_{T}(W^{1,q}(\Omega))}^{\alpha})\\
			&\lesssim T^{(\frac{1}{\alpha p'}-\frac{1}{p})\alpha}\|u-v\|_{E(T)}(\|u\|_{E(T)}^{\alpha}+\|v\|_{E(T)}^{\alpha})\\
			&\lesssim T^{1-\frac{\alpha+1}{p}}(\|u\|_{E(T)}^{\alpha}+\|v\|_{E(T)}^{\alpha})\|u-v\|_{E(T)}.
		\end{alignat*} 	
	\end{itemize}
Summarizing, and using Remark \ref{remark},  we obtain for $0<T<1$,
	\begin{align*}
		\|\Phi(u)\|_{E(T)}\leq C\|u_{0}\|_{H^{1}_{D}(\Omega)}+ CT^{1-\frac{\alpha+1}{p}}\|u\|_{E(T)}^{\alpha+1}
		\end{align*}
		and
		\begin{align*}
		\|\Phi(u)-\Phi(v)\|_{E(T)}\leq CT^{1-\frac{\alpha+1}{p}}(\|u\|_{E(T)}^{\alpha}+\|v\|_{E_(T)}^{\alpha})\|u-v\|_{E(T)}.
	\end{align*}
	If  $\|u\|_{E(T)},\|v\|_{E(T)}<R$, and
	$$ C\|u_{0}\|_{H^{1}_{D}(\Omega)}+ CT^{1-\frac{\alpha+1}{p}} R^{\alpha+1}\leq R,$$
then, choosing $R=2C\|u_{0}\|_{H^{1}_{D}(\Omega)}$ and $T\in [0,1]$ such that
	$$CT^{1-\frac{\alpha+1}{p}} R^{\alpha}\leq \frac{1}{2},$$
	we conclude that
	\begin{equation*}
		\|\Phi(u)-\Phi(v)\|_{E(T)}\leq \frac{1}{2}\|u-v\|_{E(T)}.
	\end{equation*}
Hence, $\Phi$ is a contraction. By the fixed-point theorem, there exists a unique 
$u\in E(T)$ such that  $\Phi(u)=u$, i.e., $u$ solves $(RNLS)$. Moreover, for any admissible pair  $(\tilde{p},\tilde{q})$,  
	\begin{alignat*}{3}
		\|u\|_{L^{\tilde{p}}_{T}(W^{1,\tilde{q}}(\Omega))}&\leq C[\|u_{0}\|_{H^{1}_{D}(\Omega)}+\||u|^{\alpha}u\|_{L^{1}_{T}(H^{1}_{D}(\Omega))}]\\
		&\leq C[\|u_{0}\|_{H^{1}_{D}(\Omega)}+\||u|^{\alpha}u\|_{L^{1}_{T}(L^{2}(\Omega))}+\|\nabla(|u|^{\alpha}u)\|_{L^{1}_{T}(L^{2}(\Omega))}]\\
		&\leq C[\|u_{0}\|_{H^{1}_{D}(\Omega)}+T^{1-\frac{\alpha+1}{p}}\|u\|_{L^{p}_{T}(W^{1,q}(\Omega))}^{\alpha+1}]\\
		&\leq C(T,\alpha,u_0)
	\end{alignat*}	
	where $q$ satisfies \eqref{eq1} and $(p,q)$ is an admissible pair.
	
	\textbf{Second case: $3\leq d\leq 6$ and $\alpha=\dfrac{4}{d-2}$}.
	
Let $q$ such that	$\dfrac{1}{q}=\dfrac{1}{2}-\dfrac{2}{d(\alpha+1)}$. Arguing as in the first case, we have
		\begin{equation*}
			\|\Phi(u)\|_{E(T)}\leq \|e^{tA_{a}}u_{0}\|_{E(T)}+ 2C\|u\|_{E(T)}^{\alpha+1}\leq \|e^{tA_{a}}u_{0}\|_{E(T)}+ 2CM^{\alpha+1}.
		\end{equation*}
		We define $\eta_{0}=\frac{1}{4}(\frac{1}{2C})^{\frac{1}{\alpha}}$, Then, for $0<\eta<\eta_{0}$ such that
		$$ \|e^{tA_{a}}u_{0}\|_{E(T)}\leq \eta,$$
		we choose $M=2\eta$ can get that
		$$\|e^{tA_{a}}u_{0}\|_{E(T)}+ 2CM^{\alpha+1}\leq M.$$
		So the fixed point arguments still hold and gives a unique solution to $(RNLS)$.

	\textbf{The Kato-smoothing effect}: Let $\varphi \in \mathfrak{B}$, where the space $\mathfrak{B}$ is defined as
	$$\mathfrak{B}:=\{\varphi\in C^{\infty}(\Omega); \text{ there exists } s>\frac{1}{2} \text{ such that } |D^{\alpha}\varphi(x)|\leq C_{\alpha}(1+|x|)^{s} \text{ for every } \alpha\}.$$
	 Applying Duhamel's formula to the equation yields
	$$\varphi u(t)=\varphi e^{tA_{a}}u_{0}+i\int_{0}^{t}\varphi e^{(t-s)A_{a}}\lambda|u|^{\alpha}u(s)ds.$$
We now estimate the norm $\|\varphi u\|_{L^{2}_{T}(H^{\frac{3}{2}_{D}(\Omega)})}$ by analyzing each term on the right-hand side. By the homogeneous Kato-smoothing effect, the first term satisfies the estimate
	$$ \|\varphi e^{tA_{a}}u_{0}\|_{L^{2}_{T}(H^{\frac{3}{2}}_{D}(\Omega))}\leq C(T)\|u_{0}\|_{H^{1}_{D}(\Omega)}.$$
	We estimate the second term using the same smoothing property and the Minkowski integral inequality
	\begin{alignat*}{3}
		\|\varphi\int_{0}^{t}e^{(t-s)A_{a}}\lambda|u|^{\alpha}u(s)ds\|_{L^{2}_{T}(H^{\frac{3}{2}}_{D}(\Omega))}&\leq \|\int_{0}^{T} 1_{\{0\leq s\leq t\}}\varphi e^{(t-s)A_{a}}\lambda|u|^{\alpha}u(s)ds\|_{L^{2}_{T}(H^{\frac{3}{2}}_{D}(\Omega))}\\
		&\leq \int_{0}^{T}(\int_{s}^{T}\|\varphi e^{(t-s) A_{a}}\lambda|u|^{\alpha}u(s)\|_{H^{\frac{3}{2}}_{D}(\Omega)}^{2} dt)^{\frac{1}{2}}ds\\
		&\leq \int_{0}^{T}(\int_{0}^{T-s}\|\varphi e^{i\tau A_{a}}\lambda|u|^{\alpha}u(s)\|_{H^{\frac{3}{2}}_{D}(\Omega)}^{2} d\tau)^{\frac{1}{2}}ds\\
		&\leq \int_{0}^{T}(\int_{0}^{T}\|\varphi e^{\tau A_{a}}\lambda|u|^{\alpha}u(s)\|_{H^{\frac{3}{2}}_{D}(\Omega)}^{2} d\tau)^{\frac{1}{2}}ds\\
		&\leq C(T) \int_{0}^{T}\||u|^{\alpha}u(s)\|_{H^{1}_{D}(\Omega)}ds.
	\end{alignat*} 
Now, let $q$ be defined by equation \eqref{eq1}, and let $p \geq 1$ be such that the pair $(p, q)$ is admissible. We can then bound the nonlinear term in $L^1_T(H^1_D(\Omega))$:
	\begin{equation*}
		\||u|^{\alpha}u\|_{L^{1}_{T}(H^{1}_{D}(\Omega))}\\
		\leq C T^{1-\frac{\alpha+1}{p}}\|u\|_{L^{p}_{T}(W^{1,q}(\Omega))}^{\alpha+1}.
	\end{equation*}
Combining all estimates, we conclude that
	$$\|\varphi u\|_{L^{2}_{T}(H^{\frac{3}{2}}_{D}(\Omega))}\leq C(T)[\|u_{0}\|_{H^{1}_{D}(\Omega)}+T^{1-\frac{\alpha+1}{2}}\|u\|_{L^{p}_{T}(W^{1,q}(\Omega))}^{\alpha+1}]<\infty.$$
	
	\textbf{Blow-up criterion}: Define 
	$$T_{\max}:=\sup\{T>0, \, u \, \text{ is a solution to (RNLS) on } [0,T[\} ,$$
If $T_{max}=\infty$, then the solution is global; otherwise, $T_{\max}<\infty$. In this latter case, there exist constants $C,\delta >0$, such that	
	$$\|u(t)\|_{H^{1}_{D}(\Omega)}>\frac{C}{(T_{\max}-t)^{\delta}}.$$
	Indeed, applying the same reasoning as in the fixed point theorem, and considering $u(t)$ as new initial data, one sees that if
$$C\|u(t)\|_{H^{1}_{D}(\Omega)}+C(T-t)^{1-\frac{\alpha+1}{p}}R^{\alpha+1}\leq R,$$
for some $R$, then necessarily $T<T_{max}$.	
Otherwise, by bootstrap argument we can construct $T^{*}>T_{\max}$ and contradicting the definition of $T_{\max}$. Choosing 
$R=2C\|u(t)\|_{H^{1}_{D}(\Omega)}$, we obtain  
	$$C(T-t)^{1-\frac{\alpha+1}{p}}\|u(t)\|_{H^{1}_{D}(\Omega)}^{\alpha}\leq \frac{1}{2},$$
For $T=T_{max}$ we have
	$$C(T_{\max}-t)^{1-\frac{\alpha+1}{p}}\|u(t)\|_{H^{1}_{D}(\Omega)}^{\alpha}> \frac{1}{2},$$
	Consequently,
	$$\|u(t)\|_{H^{1}_{D}(\Omega)}>\frac{C}{(T_{\max}-t)^{\delta}},$$
	where $\delta=\frac{1}{\alpha}(1-\frac{\alpha+1}{p})>0$.

	\textbf{The unconditional uniqueness}: Assume that 
$u$ and $v$ are two solutions of $(RNLS)$.  Then, 
	\begin{alignat*}{3}
		\||u|^{\alpha}u-|v|^{\alpha}v\|_{L^{2}(\Omega)}&\lesssim \|u-v\|_{L^{q}(\Omega)}(\|u\|_{L^{\alpha\tilde{q}}(\Omega)}^{\alpha}+\|v\|_{L^{\alpha\tilde{q}}(\Omega)}^{\alpha})\\
		&\lesssim \|u-v\|_{L^{q}(\Omega)}(\|u\|_{H^{1}_{D}(\Omega)}^{\alpha}+\|v\|_{H^{1}_{D}(\Omega)}^{\alpha}).
	\end{alignat*}
	Consequently, there exists a constant 
$C>0$ such that
	\begin{equation*}
		\||u|^{\alpha}u-|v|^{\alpha}v\|_{L^{1}_{T}(L^{2}(\Omega))}\leq CT^{1-\frac{1}{a}}\|u-v\|_{L^{a}_{T}(L^{q}(\Omega))}(\|u\|_{L^{\infty}(H^{1}_{D}(\Omega))}^{\alpha}+\|v\|_{L^{\infty}(H^{1}_{D}(\Omega))}^{\alpha}),
	\end{equation*}
	where $ \frac{1}{2}=\frac{1}{q}+\frac{1}{\tilde{q}}$, $1\leq a\leq p$ and $2\leq \alpha\tilde{q}\leq \frac{2d}{d-2}.$
	
	It follows that
	$$\|u-v\|_{L^{p}_{T}(L^{q}(\Omega))}\leq CT^{1-\frac{1}{a}}\|u-v\|_{L^{a}_{T}(L^{q}(\Omega))}(\|u\|_{L^{\infty}(H^{1}_{D}(\Omega))}^{\alpha}+\|v\|_{L^{\infty}(H^{1}_{D}(\Omega))}^{\alpha}),$$
	By Lemma 4.2.2 in \cite{C2003}, we deduce that $u=v$.
\end{proof}
\section{$L^{2}$- Local well-posedness}
This section is devoted to the proof of Theorem \ref{th3}.

\begin{proof}[Proof of Theorem \ref{th3}]
Let $u_0 \in L^2$ and fix $R, T > 0$. Let $p > 2$ be such that $(p, 2(\alpha+1))$ is an admissible pair. We introduce the space	
		$$E(T)=\{u\in L^{\infty}_{T}(L^{2}(\Omega))\cap L^{p}_{T}(L^{q}(\Omega));\;\|u\|_{E(T)}=\|u\|_{L^{\infty}_{T}(L^{2}(\Omega))}+\|u\|_{L^{p}_{T}(L^{q}(\Omega))}\leq R\}.$$
	It is well Known that $(E(T),\|\cdot\|_{E(T)})$ is a Banach space.
	
Our goal is to prove that the operator
	\begin{align*}
		\Phi:&E(T)\longrightarrow E(T)\\
		&u\mapsto \Phi(u)(t):=e^{tA_{a}}u_{0}+i\int_{0}^{t}e^{(t-s)A_{a}}(\lambda |u|^{\alpha}u)(s)ds
	\end{align*}
is a contraction for suitable choices of 
$R,T>0$. By the definition of $\Phi$ and Strichartz estimates, we obtain
	\begin{alignat*}{3}
		\|\Phi(u)\|_{E(T)}&\leq \|e^{tA_{a}}u_{0}\|_{E(T)}+\|\int_{0}^{t}e^{(t-s)A_{a}}(\lambda |u|^{\alpha}u)(s)ds\|_{E(T)}\\
		&\leq C\big(\|u_{0}\|_{L^{2}(\Omega)}+\|(\lambda |u|^{\alpha}u)\|_{L^{1}_{T}(L^{2}(\Omega))}\big)\\
		&\leq C\big(\|u_{0}\|_{L^{2}(\Omega)}+\|u\|_{L^{\alpha+1}_{T}(L^{2(\alpha+1)}(\Omega))}^{\alpha+1}\big)\\
		&\leq C[\|u_{0}\|_{L^{2}(\Omega)}+T^{1-\frac{\alpha+1}{p}}\|u\|_{L^{p}_{T}(L^{q}(\Omega))}^{\alpha+1}].
	\end{alignat*}	
Choosing $R=2C\|u_{0}\|_{L^{2}}$, the inequality	
	$$ C\big(\|u_{0}\|_{L^{2}(\Omega)}+T^{1-\frac{\alpha+1}{p}}\|u\|_{L^{p}_{T}(L^{q}(\Omega))}^{\alpha+1}\big)\leq R,$$
	implies that
	\begin{equation}\label{eq21}
		T^{1-\frac{\alpha+1}{p}}R^{\alpha}\leq \frac{1}{2}. 
	\end{equation}
	On the other hand, for $u,v\in E(T)$, we estimate
	\begin{alignat*}{3}
		\||u|^{\alpha}u-|v|^{\alpha}v\|_{L^{1}_{T}(L^{2}(\Omega))}&\lesssim\||u-v|(|u|^{\alpha}+|v|^{\alpha})\|_{L^{1}_{T}(L^{2}(\Omega))}\\
		&\lesssim \|u-v\|_{L^{p}_{T}(L^{q}(\Omega))}(\||u|^{\alpha}\|_{L^{p'}_{T}(L^{\tilde{q}}(\Omega))}+\||v|^{\alpha}\|_{L^{p'}_{T}(L^{\tilde{q}}(\Omega))})\\
		&\lesssim \|u-v\|_{L^{p}_{T}(L^{q}(\Omega))}(\|u\|_{L^{\alpha p'}_{T}(L^{\alpha\tilde{q}}(\Omega))}^{\alpha}+\|v\|_{L^{\alpha p'}_{T}(L^{\alpha\tilde{q}}(\Omega))}^{\alpha})\\
		&\lesssim T^{1-\frac{\alpha+1}{p}}\|u-v\|_{E(T)}(\|u\|_{E(T)}^{\alpha}+\|u\|_{E(T)}^{\alpha})\\
		&\leq C T^{1-\frac{\alpha+1}{p}}(\|u\|_{E(T)}^{\alpha}+\|u\|_{E(T)}^{\alpha})\|u-v\|_{E(T)}.
	\end{alignat*}
	Consequently we have for $0<T<1$, 
	\begin{equation}
		\|\Phi(u)-\Phi(v)\|_{E(T)}\leq CT^{1-\frac{\alpha+1}{p}}(\|u\|_{E(T)}^{\alpha}+\|u\|_{E(T)}^{\alpha})\|u-v\|_{E(T)}.
	\end{equation}
	Then, 
	\begin{equation}
		\|\Phi(u)-\Phi(v)\|_{E(T)}\leq CT^{1-\frac{\alpha+1}{p}}R^{\alpha}\|u-v\|_{E(T)}.
	\end{equation}
	By choosing $0<T<1$ such that
	$$CT^{1-\frac{\alpha+1}{p}}R^{\alpha}\leq \frac{1}{2},$$
the operator $\Phi$ becomes a contraction. Hence, by the fixed point theorem, there exists a unique $u\in E(T)$ satisfying $\Phi (u)=u$, which is the solution to $(RNLS)$.
	
Let $(\tilde{p},\tilde{q})$ be an admissible pair. Then, 
	\begin{alignat*}{3}
		\|u\|_{L^{\tilde{p}}_{T}(L^{\tilde{q}}(\Omega))}&\leq C\big(\|u_{0}\|_{L^{2}(\Omega)}+\||u|^{\alpha}u\|_{L^{1}_{T}(L^{2}(\Omega))}\big)\\
		&\leq C\big(\|u_{0}\|_{L^{2}(\Omega)}+T^{1-\frac{\alpha+1}{p}}\|u\|_{L^{p}_{T}(L^{q}(\Omega))}^{\alpha+1}\big)<\infty,
	\end{alignat*}	
	where $p$ be such that $(p,2(\alpha+1))$ is an admissible pair. This implies that $u\in L^{\tilde{p}}_{T}(L^{\tilde{q}}(\Omega))$.

The Kato smoothing effect and the blow-up criterion can be established in the same way as in the $H^1-$case.
	
\textbf{Global existence}: Let $\lambda\in\mathbb{R}$. We have
\begin{equation}\label{mass}
	\partial_{t}\int_{\Omega}|u(t,x)|^{2}dx=-2\int_{\Omega}|(-\Delta)^{\frac{1}{4}}a(x)u(t,x)|^{2}dx<0.
\end{equation}
In particular, $\|u(t)\|_{L^{2}(\Omega)}\leq \|u(0)\|_{L^{2}(\Omega)}$ for all $t\in\mathbb{R}$. Therefore, by the blow-up criterion, it follows that $T_{\max}(u_0)=\infty$. 
\end{proof}	

\appendix
\section{ Characterization of the space $H^s_D(\Omega)$}

The aim of this section is to characterize the spaces $H^s_D(\Omega)$ ($s\geq 0$) in terms of standard Sobolev spaces and boundary trace operators. Throughout this section, we assume that $\mathcal{K} \subset \mathbb{R}^d$ ($d \ge 2$) is a compact set with smooth boundary $\Gamma = \partial\mathcal{K}$, and we let $\Omega = \mathbb{R}^d \setminus \mathcal{K}$ denote the corresponding exterior domain. Recall that the space $H^s_D(\Omega)$ is defined as in Definition~ \ref{def H_D^s}.

The following proposition extends the classical result of R.~Seeley \cite{Seeley1972} to the setting of exterior domains.
\begin{proposition} \label{CaractérisationH^s_D} Let $s \ge 0$ such that $s \neq 2k + 1/2$ for all $k \in \mathbb{N}$. Then $H^s_D(\Omega)$ is isomorphic (with equivalent norms) to the closed subspace of $H^s(\Omega)$ defined by
\[
H^s_D(\Omega) = \left\{ u \in H^s(\Omega) \;\middle|\; \Delta^j u\big|_{\Gamma} = 0 \quad \text{for all } j \in \mathbb{N} \text{ such that } 2j + \frac{1}{2} < s \right\}.
\]

\end{proposition}

\begin{proof}


The proof proceeds by first establishing the result on the fundamental interval $s \in [0, 2]$, and then extending it to all $s \ge 0$ via the equivalence $u \in D(A^{s/2}) \iff A^k u \in D(A^{(s-2k)/2})$,
where the operator $A = -\Delta_D + I$ is defined on $L^2(\Omega)$ with domain $D(A) = H^2_D(\Omega) = \{ u \in H^2(\Omega) \mid u|_\Gamma = 0 \}$.
\subsection*{Step 1: The Base Interval $s \in [0, 2]$}

To handle the case $s \in [0, 2]$, we rely on an interpolation argument based on the following classical result regarding the domains of fractional powers of positive self-adjoint operators.

\begin{lemma}\label{interp-domain}
Let $A$ be a positive self-adjoint operator on a Hilbert space $H$ satisfying $\langle Ax, x \rangle_H \ge \delta \|x\|_H^2$ for all $x \in D(A)$ and some $\delta > 0$. Let $\alpha, \beta \ge 0$. Then, for every $\theta \in (0, 1)$,
\[
\left( D(A^\alpha), D(A^\beta) \right)_{\theta, 2} = D\left(A^{(1-\theta)\alpha + \theta\beta}\right),
\]
where $(\cdot, \cdot)_{\theta, 2}$ denotes the real interpolation functor.
\end{lemma}

For a proof of this result, see, e.g., \cite[Corollary 3.3]{Lunardi2018}. 

Since $A$ satisfies the hypotheses of Lemma~\ref{interp-domain}, setting $\alpha = 0$, $\beta = 1$, and $\theta = s/2 \in (0, 1)$ yields:
\begin{equation}\label{H^s_D_interpolation}
    H^s_D(\Omega) = \left( L^2(\Omega), H^2_D(\Omega) \right)_{s/2, 2}.
\end{equation}

To identify this space with standard Sobolev spaces, we set:
\[
H^s_0(\Omega) := 
\begin{cases}
H^s(\Omega), & \text{if } 0 \le s < 1/2, \\[1ex]
\left\{ u \in H^s(\Omega) \;\middle|\; u\big|_\Gamma = 0 \right\}, & \text{if } 1/2 < s \le 2.
\end{cases}
\]
We also recall Seeley's classical interpolation result \cite{Seeley1972} on the half-space $\mathbb{R}^d_+ = \{ (x', x_d) \in \mathbb{R}^{d-1} \times (0, +\infty) \}$.

\begin{lemma}[Seeley \cite{Seeley1972}]
\label{lem:seeley_halfspace}
For any $s \in [0, 2]$ with $s \neq 1/2$, the real interpolation space $(L^2(\mathbb{R}^d_+), H^2_D(\mathbb{R}^d_+))_{s/2, 2}$ is given by:
\[
\left( L^2(\mathbb{R}^d_+), H^2_D(\mathbb{R}^d_+) \right)_{s/2, 2} = H^s_0(\mathbb{R}^d_+).
\]
\end{lemma}

Since $\mathcal{K}$ is compact, choose $R > 0$ such that $\mathcal{K} \subset B(0, R/2)$. Let $(\psi_0, \psi_\infty)$ be a smooth partition of unity on $\overline{\Omega}$ such that $\psi_0 \in C^\infty_c(\overline{\Omega})$ with $\psi_0 \equiv 1$ near $\Gamma$, and $\psi_\infty \in C^\infty(\overline{\Omega})$ with $\psi_\infty \equiv 1$ for $|x| \ge R$. Every $u \in L^2(\Omega)$ admits the decomposition $u = \psi_0 u + \psi_\infty u$.

Assume now that $u \in (L^2(\Omega), H^2_D(\Omega))_{s/2, 2}$ for $s \in (0, 2)$ with $s \neq 1/2$.

\paragraph{Far-field analysis ($\psi_\infty u$):}
Since $\operatorname{supp}(\psi_\infty) \cap \Gamma = \emptyset$, extending $\psi_\infty u$ by zero across $\Gamma$ defines a bounded linear extension operator $E_{\psi_\infty}$ from $\Omega$ to $\mathbb{R}^d$. Specifically:
\begin{itemize}
    \item $E_{\psi_\infty} : L^2(\Omega) \longrightarrow L^2(\mathbb{R}^d)$ is bounded;
    \item $E_{\psi_\infty} : H^2_D(\Omega) \longrightarrow H^2(\mathbb{R}^d)$ is bounded (the vanishing condition near $\Gamma$ prevents jump discontinuities across the boundary).
\end{itemize}
By exactness of real interpolation, $E_{\psi_\infty}$ maps $(L^2(\Omega), H^2_D(\Omega))_{s/2, 2}$ continuously into
\[
\left( L^2(\mathbb{R}^d), H^2(\mathbb{R}^d) \right)_{s/2, 2} = H^s(\mathbb{R}^d).
\]
Restricting back to $\Omega$, we deduce that $\psi_\infty u \in H^s(\Omega)$. Furthermore, since $\psi_\infty u \equiv 0$ in a neighborhood of $\Gamma$, we conclude that $\psi_\infty u \in H^s_0(\Omega)$.

\paragraph{Near-boundary analysis ($\psi_0 u$):}
To analyze $\psi_0 u$, we cover the compact boundary $\Gamma$ with a finite collection of open sets $\{U_j\}_{j=1}^N$ equipped with $C^\infty$-diffeomorphisms $\Phi_j : U_j \to Q := (-1, 1)^d$ satisfying
\[
\Phi_j(U_j \cap \Omega) = Q^+ := \{ (x', x_d) \in Q \mid x_d > 0 \} \quad \text{and} \quad \Phi_j(U_j \cap \Gamma) = \{ (x', x_d) \in Q \mid x_d = 0 \}.
\]
Let $\{\eta_j\}_{j=1}^N \subset C^\infty_c(U_j)$ be a smooth partition of unity of $\operatorname{supp}(\psi_0)$ subordinate to $\{U_j\}_{j=1}^N$. We decompose the near-boundary component as $\psi_0 u = \sum_{j=1}^N u_j$, where $u_j := \eta_j \psi_0 u$ has compact support in $U_j \cap \overline{\Omega}$.

For each $j \in \{1, \dots, N\}$, we consider the multiplication operator $T_j : u \mapsto \eta_j \psi_0 u$:
\begin{enumerate}
    \item \textbf{Continuity on $L^2(\Omega)$:} Since $\eta_j \psi_0 \in C^\infty_c(U_j \cap \overline{\Omega})$, $T_j$ satisfies $\|T_j u\|_{L^2(\Omega)} \le C \|u\|_{L^2(\Omega)}$.
    \item \textbf{Continuity on $H^2_D(\Omega)$:} By Leibniz's rule, $T_j$ acts boundedly on $H^2(\Omega)$. Moreover, for any $u \in H^2_D(\Omega)$, $(T_j u)|_\Gamma = (\eta_j \psi_0)|_\Gamma \cdot u|_\Gamma = 0$, so $T_j(H^2_D(\Omega)) \subset H^2_D(\Omega)$.
\end{enumerate}
By interpolation exactness, $T_j$ maps $(L^2(\Omega), H^2_D(\Omega))_{s/2, 2}$ continuously into itself, so each $u_j \in (L^2(\Omega), H^2_D(\Omega))_{s/2, 2}$.

For each $j$, set $v_j := u_j \circ \Phi_j^{-1}$, extended by zero outside $Q^+$. The smooth diffeomorphism $\Phi_j$ induces continuous equivalences:
\begin{enumerate}
    \item[\rm (a)] $u_j \in H^s(\Omega) \iff v_j \in H^s(\mathbb{R}^d_+)$ with equivalent Sobolev norms;
    \item[\rm (b)] $u_j|_\Gamma = 0 \iff v_j|_{x_d = 0} = 0$;
    \item[\rm (c)] $u_j \in \left( L^2(\Omega), H^2_D(\Omega) \right)_{s/2, 2} \iff v_j \in \left( L^2(\mathbb{R}^d_+), H^2_D(\mathbb{R}^d_+) \right)_{s/2, 2}$.
\end{enumerate}
Applying Lemma~\ref{lem:seeley_halfspace}, we obtain $v_j \in H^s_0(\mathbb{R}^d_+)$, which implies $u_j \in H^s_0(\Omega)$. Summing over $j$, we conclude that $\psi_0 u = \sum_{j=1}^N u_j \in H^s_0(\Omega)$, which completes the proof for $s \in (0, 2) \setminus \{1/2\}$.

Conversely, assume that $u \in H^s_0(\Omega)$ for $s \in (0, 2) \setminus \{1/2\}$. 

\paragraph{Far-field term ($\psi_\infty u$):}
Extending $\psi_\infty u$ by zero across $\Gamma$ gives $E(\psi_\infty u) \in H^s(\mathbb{R}^d) = (L^2(\mathbb{R}^d), H^2(\mathbb{R}^d))_{s/2, 2}$. Choose a cutoff function $\varphi \in C^\infty(\overline{\Omega})$ such that $\varphi \equiv 1$ on $\operatorname{supp}(\psi_\infty)$ and $\varphi \equiv 0$ in a neighborhood of $\Gamma$. Consider the operator $R_\varphi v := R(\varphi v)$, where $R$ denotes the restriction operator from $\mathbb{R}^d$ to $\Omega$. It is straightforward to check that:
\begin{itemize}
    \item $R_\varphi : L^2(\mathbb{R}^d) \longrightarrow L^2(\Omega)$ is bounded;
    \item $R_\varphi : H^2(\mathbb{R}^d) \longrightarrow H^2_D(\Omega)$ is bounded, since the condition $\varphi \equiv 0$ near $\Gamma$ ensures that $(R_\varphi v)|_\Gamma = 0$ for all $v \in H^2(\mathbb{R}^d)$.
\end{itemize}
By interpolation exactness, $R_\varphi$ maps $(L^2(\mathbb{R}^d), H^2(\mathbb{R}^d))_{s/2, 2}$ continuously into $(L^2(\Omega), H^2_D(\Omega))_{s/2, 2}$. Since $R_\varphi E(\psi_\infty u) = \psi_\infty u$, it follows that
\[
\psi_\infty u \in \left( L^2(\Omega), H^2_D(\Omega) \right)_{s/2, 2}.
\]

\paragraph{Near-boundary term ($\psi_0 u$):}
It remains to show that $\psi_0 u \in (L^2(\Omega), H^2_D(\Omega))_{s/2, 2}$. Since $u \in H^s_0(\Omega)$, each localized component $u_j = \eta_j \psi_0 u$ belongs to $H^s_0(\Omega)$ for $j = 1, \dots, N$. Transporting to the half-space via the diffeomorphism $\Phi_j$, we have $v_j := u_j \circ \Phi_j^{-1} \in H^s_0(\mathbb{R}^d_+)$. By Seeley's result (Lemma~\ref{lem:seeley_halfspace}),
\[
v_j \in H^s_0(\mathbb{R}^d_+) = \left( L^2(\mathbb{R}^d_+), H^2_D(\mathbb{R}^d_+) \right)_{s/2, 2}.
\]
Mapping back to $\Omega$, this implies that $u_j \in (L^2(\Omega), H^2_D(\Omega))_{s/2, 2}$ for each $j \in \{1, \dots, N\}$. Summing over $j$, we obtain $\psi_0 u = \sum_{j=1}^N u_j \in (L^2(\Omega), H^2_D(\Omega))_{s/2, 2}$.

Combining both parts yields $u = \psi_0 u + \psi_\infty u \in (L^2(\Omega), H^2_D(\Omega))_{s/2, 2} = H^s_D(\Omega)$.

\bigskip
Summarizing the results for the base interval, we have shown that $H^s_D(\Omega) = H^s_0(\Omega)$ for all $s \in [0, 2] \setminus \{1/2\}$, which completes Step~1.
\subsection*{Step 2: Extension to General $s \ge 0$}

Let $s \ge 0$ with $s \neq 2k + 1/2$ for all $k \in \mathbb{N}_0$. Let $k = \lfloor s/2 \rfloor \in \mathbb{N}_0$ be the unique integer such that:
\[
2k \le s < 2k + 2.
\]
Set $\sigma = s - 2k \in [0, 2)$. Note that $\sigma \neq 1/2$ because $s \neq 2k + 1/2$.

By functional calculus, $A^{s/2} = A^k A^{\sigma/2}$. Therefore, a distribution $u \in L^2(\Omega)$ satisfies $u \in D(A^{s/2})$ if and only if:
\begin{equation} \label{eq:reduction}
u \in D(A^k) \quad \text{and} \quad A^k u \in D(A^{\sigma/2}).
\end{equation}
By standard elliptic regularity applied iteratively (Agmon--Douglis--Nirenberg), the domain of the integer power $A^k = (-\Delta + I)^k$ is given by:
\[
D(A^k) = \left\{ u \in H^{2k}(\Omega) \;\middle|\; \Delta^j u\big|_\Gamma = 0 \quad \text{for } j = 0, 1, \dots, k-1 \right\}.
\]
Since $v = A^k u \in D(A^{\sigma/2})$ with $\sigma \in [0, 2] \setminus \{1/2\}$, Step 1 asserts that:
\begin{enumerate}
    \item $v = (-\Delta + I)^k u \in H^\sigma(\Omega)$, which implies by $H^{2k}$-elliptic regularity of $A^k$ that $u \in H^{2k+\sigma}(\Omega) = H^s(\Omega)$.
    \item Boundary condition on $v$:
    \begin{itemize}
        \item If $0 \le \sigma < 1/2$ (i.e., $2k \le s < 2k + 1/2$), no additional boundary condition is imposed on $v = A^k u$.
        \item If $1/2 < \sigma < 2$ (i.e., $2k + 1/2 < s < 2k + 2$), $v\big|_\Gamma = 0$, which means:
        \[
        (-\Delta + I)^k u\Big|_\Gamma = 0.
        \]
    \end{itemize}
\end{enumerate}
Expanding by the binomial theorem yields:
\[
(-\Delta + I)^k u= \sum_{l=0}^k \binom{k}{l} (-\Delta)^l u = (-1)^k \Delta^k u + \sum_{l=0}^{k-1} \binom{k}{l} (-\Delta)^l u.
\]
Restricting to the boundary $\Gamma$ and using the conditions $\Delta^l u\big|_\Gamma = 0$ for $l < k$:
\[
(A^k u)\big|_\Gamma = (-1)^k \Delta^k u\big|_\Gamma.
\]

Thus:
\begin{itemize}
    \item If $2k \le s < 2k + 1/2$: No condition is required on $(A^k u)\big|_\Gamma$. The highest boundary condition present is $\Delta^{k-1} u\big|_\Gamma = 0$, which corresponds exactly to $2j + 1/2 < s$ (since $2(k-1)+1/2 < 2k \le s$, but $2k+1/2 > s$).
    \item If $2k + 1/2 < s < 2k + 2$: The condition $(A^k u)\big|_\Gamma = 0$ is equivalent to:
    \[
    \Delta^k u\big|_\Gamma = 0.
    \]
    This adds $j = k$ to the set of boundary conditions. This matches $2j + 1/2 < s$ because $2k + 1/2 < s$.
\end{itemize}

Combining all cases yields:
\[
H^s_D(\Omega) = \left\{ u \in H^s(\Omega) \;\middle|\; \Delta^j u\big|_\Gamma = 0 \quad \text{for all } j \in \mathbb{N} \text{ such that } 2j + \frac{1}{2} < s \right\}.
\]
\end{proof}
\begin{lemma}
For any $T > 0$ and any $f \in L^1_T(L^2(\Omega))$, we have
\[
\left\|\chi \int_{0}^{t}e^{(t-\tau)A_{a}}f(\tau)\,d\tau\right\|_{L^{2}_{T}(H^{\frac{1}{2}}_{D}(\Omega))} \le C(T) \|f\|_{L^1_T(L^2(\Omega))}.
\]
\end{lemma}

\begin{proof}
Using the triangle inequality in $H^{\frac{1}{2}}_D(\Omega)$ followed by Minkowski's integral inequality, we obtain
\begin{align*}
\left\|\chi \int_{0}^{t}e^{(t-\tau)A_{a}}f(\tau)\,d\tau\right\|_{L^{2}_{T}(H^{\frac{1}{2}}_{D}(\Omega))}
&\le \left\| \int_{0}^{T} \mathbf{1}_{\{0\le \tau \le t\}} \left\|\chi e^{(t-\tau)A_{a}}f(\tau)\right\|_{H^{\frac{1}{2}}_{D}(\Omega)} d\tau \right\|_{L^{2}_{T}} \\
&\le \int_{0}^{T} \left( \int_{\tau}^{T} \left\|\chi e^{(t-\tau)A_{a}}f(\tau)\right\|_{H^{\frac{1}{2}}_{D}(\Omega)}^2 dt \right)^{\frac{1}{2}} d\tau \\
&= \int_{0}^{T} \left( \int_{0}^{T-\tau} \left\|\chi e^{sA_{a}}f(\tau)\right\|_{H^{\frac{1}{2}}_{D}(\Omega)}^2 ds \right)^{\frac{1}{2}} d\tau \\
&\le \int_{0}^{T} \left\|\chi e^{\cdot A_{a}}f(\tau)\right\|_{L^{2}_{T}(H^{\frac{1}{2}}_{D}(\Omega))} d\tau.
\end{align*}
Applying the homogeneous local smoothing estimate for $s=0$ to $f(\tau) \in L^2(\Omega)$ for a.e.\ $\tau \in (0,T)$ yields
\[
\left\|\chi \int_{0}^{t}e^{(t-\tau)A_{a}}f(\tau)\,d\tau\right\|_{L^{2}_{T}(H^{\frac{1}{2}}_{D}(\Omega))}
\le C(T) \int_{0}^{T} \|f(\tau)\|_{L^2(\Omega)}\,d\tau = C(T)\|f\|_{L^1_T(L^2(\Omega))}. \qedhere
\]
\end{proof} 
 

\end{document}